\documentclass[11pt]{article}
\usepackage[a4paper,margin=27mm]{geometry}
\usepackage[T1]{fontenc}
\usepackage{amsmath,amssymb,amsthm,mathtools,booktabs}
\usepackage[hidelinks]{hyperref}
\hypersetup{pdftitle={Positive sectional curvature on S3 x S3 by second variation},
 pdfauthor={Shaoqiang Deng, Zhiguang Hu, Jifu Li}}
\newtheorem{theorem}{Theorem}[section]
\newtheorem{proposition}[theorem]{Proposition}
\newtheorem{lemma}[theorem]{Lemma}

\theoremstyle{remark}
\newcommand{\R}{\mathbb R}
\newcommand{\eps}{\varepsilon}\newcommand{\Gr}{\operatorname{Gr}}
\newcommand{\im}{\operatorname{Im}}\newcommand{\ad}{\operatorname{Ad}}
\newcommand{\sk}{\operatorname{sk}}\newcommand{\Sec}{\operatorname{sec}}

\numberwithin{equation}{section}
\title{Positive sectional curvature on $S^3\times S^3$ by second variation\thanks{Supported by NSFC (no.\ 12131012).}}
\author{Shaoqiang Deng$^1$ \qquad Zhiguang Hu$^2$ \qquad Jifu Li$^3$}
\date{}
\begin{document}
\maketitle
\begin{abstract}
We give a second-variation construction of metrics of positive sectional curvature on the product of two three-spheres. The background metric is obtained by deforming a nonnegatively curved quotient along a single circle. Each background flat carries two quaternionic moments. One stays fixed and the other rotates, allowing the second derivative of a single tensor along the circle to supply the curvature gain at the exceptional flats. We minimize over variations of both the base point and the tangent plane and obtain a uniform positive lower bound with explicit rational parameters. A second construction varies the inertias in both acting groups. For sufficiently small parameters we distinguish both families, up to isometry and scale, from the specified perturbation family of Guo, Fang and Lu. Since the product has Euler characteristic zero, the resulting metrics give six-dimensional counterexamples to the positive-curvature case of Hopf's sign conjecture.
\end{abstract}

\section{Introduction}
Guo, Fang and Lu constructed a metric of positive sectional curvature on $S^3\times S^3$ \cite{GFL}. On this even-dimensional manifold the Euler characteristic vanishes, so the construction gives a counterexample to the positive-curvature case of Hopf's sign conjecture. In their deformation a flat torus remains on which the second-order coefficient vanishes. They use the mean of the cubic coefficient and a Poisson equation on that torus to obtain pointwise positivity \cite[Sections 6--7]{GFL}. We give another construction in which the minimum over all points and planes is already strictly positive at second order in the perturbation.

Regard each three-sphere as the group of unit quaternions. Let $G_0$ be the isotropic quotient metric defined in Section~\ref{sec:short-metric}, and let $Z$ generate simultaneous left multiplication on both factors by $\exp(sU)$, where $U=-\mathbf j-\mathbf i$. The circle deformation changes the inverse metric by one rank-one tensor,
\[
 \widehat G_\eps^{-1}=G_0^{-1}+\eps Z\otimes Z .
\]
The background $\widehat G_\eps$ has two families of zero-curvature planes. The same perturbing tensors work on both families.

\begin{theorem}[Single-circle construction]\label{thm:circle}
The metric $\widehat g_{\eps,t}$ defined in \eqref{eq:circle-metric} satisfies
\[
 \min_{P\in\Gr_2(TM)}\Sec_{\widehat g_{\eps,t}}(P)
     \ge \frac{\eps^2t^2}{800},\qquad
 0<\eps\le 2^{-3200},\qquad 0<|t|\le 2^{-2200}\eps .
\]
The circle acts isometrically on $\widehat G_\eps$ and nonisometrically on $\widehat g_{\eps,t}$ throughout this range.
\end{theorem}
For instance, $\eps=2^{-3200}$ and $t=\pm2^{-5400}$ give a lower bound of $2^{-17200}/800$. Its coefficients in the Hopf frame are rational functions of the quaternion coordinates and the parameters. A formula in a fixed global frame is given in Appendix~\ref{sec:frame-formula}.

The reason for deforming the background is visible on a flat. An oriented great circle in $S^3$ has a left and a right unit imaginary moment. On a flat of $\widehat G_\eps$, the right moment is constant and the left one rotates about the axis $U$. Consequently the linearized curvature of a quadratic correction on that flat is a second Lie derivative along $Z$. At the exceptional flags where the isotropic correction vanishes, this derivative contributes exactly $1/80$ to the limiting normalized coefficient. A pointwise calculation at the background plane alone would miss the loss from moving the plane. In the first flat family a symmetry reduces the eight normal variables to two real coefficient matrices of order two. In the second, variations of the plane at fixed base have rank seven, and a transverse base variation supplies the eighth direction. Sections~\ref{sec:short-algebra} and~\ref{sec:short-closure} give the resulting uniform lower bound. Appendix~\ref{sec:short-remainder} gives the numerical parameter range.

A second way of moving the moments is to vary the principal inertias on both acting groups. The moments then move together on one family and with opposite signs in one direction on the other. The same isotropic normal forms yield an explicit lower bound $\eps^2t^2/320$ for the resulting metrics $g_{\eps,t}$ (Theorem~\ref{thm:main}). Since $\chi(S^3\times S^3)=\chi(S^3)^2=0$, both constructions give the topological consequence above. P\"uttmann and Searle's theorem implies that a positively curved closed six-manifold with an effective isometric circle action has positive Euler characteristic \cite{PS}. The action that produces the background variation must therefore lose its isometry in the resulting metric. For nonisometric circle actions in constructions on homotopy eleven-spheres see \cite{DHZ}.

\begin{theorem}[Intrinsic comparison]\label{thm:separate}
For sufficiently small parameters the metrics $\widehat g_{\eps,t}$ and $g_{\eps,t}$ are nonhomothetic to every sufficiently small member of the Guo--Fang--Lu perturbation family \cite[(3.27)]{GFL} with its specified coefficients.
\end{theorem}
Here homothety allows both a diffeomorphism and multiplication by a positive constant. In the isotropic limits the diagonal and antidiagonal can be recognized from the dimension of the set of zero planes over a point. Their volumes relative to the total volume distinguish the two limiting backgrounds after normalization. Section~\ref{sec:comparison-gfl} uses this distinction to separate neighborhoods of the limits. The comparison has its own small-parameter neighborhoods.

Quotients of products give nonnegative curvature through Cheeger's construction \cite{Cheeger}; M\"uter's analysis of their surviving flat planes is discussed in \cite{Ziller}. On $S^2\times S^2$, Bettiol used a Cheeger deformation and a conformal perturbation to obtain positive biorthogonal curvature \cite{Bettiol}. Brendle and Hung obtained positive sectional curvature by a third-order deformation \cite{BH}. Fang and Wu varied the acting-group metric so that the common normal to a pair of great circles moves along a flat, leading to a second-variational proof \cite{FW}. On $S^3\times S^3$ there are two independent moments and two distinct incidences between them. The circle chosen here fixes one of those moments on every flat, including all the planes over the diagonal and antidiagonal. Our earlier rational construction on $S^2\times S^2$ used a redundant frame \cite{DHL}; in this paper the quaternionic Hopf fields give a global frame.

\section{The background and the perturbing tensors}\label{sec:short-metric}
Use the round product on $M=S^3\times S^3$ and identify the imaginary quaternions with $\R^3$ using $(e_1,e_2,e_3)=(-\mathbf j,-\mathbf k,-\mathbf i)$. Imaginary multiplication is $ab=-a\cdot b-a\times b$. All matrices below are in the right Hopf frames $e_i p,e_i q$. A positive symmetric matrix denotes a covariant metric; stars are round adjoints. Set
\[
 V_+x=(xp,xq),\quad V_-x=(-px,-qx),\quad U=e_1+e_3,\quad Z=V_+U,\qquad
 C_0=I+V_+V_+^*+V_-V_-^* .
\]
The circle acts by simultaneous left multiplication by $\exp(sU)$. For its deformation write $C=\widehat C_\eps$, $G=\widehat G_\eps$ and set
\begin{equation}\label{eq:circle-metric}
 C=C_0+\eps ZZ^*,\qquad G=C^{-1},\qquad
 \widehat g_{\eps,t}=G+G\big[\eps tT+t^2(\eps^2K-S/32)\big]G .
\end{equation}
Here $Z$ is a column. To specify the three sources, let $a=e_1,b=e_2$,
$qp^{-1}=w+v$, $u=\im(pa)$, $v_p=\im(pb)$ and $v_q=\im(qb)$.
Put $P(h)=|h|^2I-hh^T$ and $\sk(h)k=h\times k$.
Write $T=T_*+32T_{\rm sep}$, where the diagonal blocks of both matrices vanish and their upper right blocks are $\sk(u+v_q)$ and $wP(v)$, respectively. Their lower left blocks are determined by symmetry. Finally set
\begin{align*}
 B_s&=P(u)+P(v_q),&
 B_d&=(u\cdot v_p)I-(uv_p^T+v_pu^T)/2,&
 B_e&=(v\cdot(u\times v_p))I,\\
 S&=\operatorname{diag}(B_s,0),&
 K&=\operatorname{diag}(F_sB_s+F_dB_d+F_eB_e,0).
\end{align*}
For the Chebyshev polynomials $T_j,U_j$ of the first and second kinds, evaluated at $w$, the weights are
\begin{align*}
10^5F_s&=63686T_2+9508T_4+1389T_6+203T_8,\\
10^5F_d&=-560331T_1+74529T_3+10906T_5+1591T_7,\\
10^5F_e&=-618034U_0+55728U_2+8131U_4+1186U_6+173U_8 .
\end{align*}

The metric is smooth wherever its background inverse exists. In the stated range $C\ge I$ and the perturbation is uniformly small, as quantified in Appendix~\ref{sec:short-remainder}. The sectional curvature of a round unit sphere is normalized to $+1$.

\section{The background flats and the circle variation}\label{short:geom}

Use the round metric to identify tangent vectors and covectors. A source
plane $P$ represents the actual plane $CP$. Put $P_+=I+\eps UU^T$,
$P_-=I$. The group $K_0=S^3\times S^3$ acts on each sphere by
$(a,b)x=axb^{-1}$. Give its factors the left-invariant metrics with
values $P_\pm^{-1}$ at the identity. The free diagonal quotient of
$M\times K_0$ is $M$ by $(x,k)\mapsto k^{-1}x$. At $(x,1)$ the
horizontal lift with sphere component $v$ has group components
$-P_\pm V_\pm^*v$. Its projection is $Cv$ and its squared norm is
$\langle v,Cv\rangle$. This gives the metric $G$. For $0\le\eps\le1/100$ the sole nonround factor has
principal entries $(\lambda,1,1)$ with $\lambda=(1+2\eps)^{-1}$.
The curvature operator is diagonal in principal bivectors by the principal-axis half-turns. Its three eigenvalues are $\lambda,\lambda,4-3\lambda$
(by the Koszul formula in a principal frame \cite{Mil}), all greater than $1/2$.

\paragraph{Zero planes and the normal Hessian.}
For an orthonormal basis $v_1,v_2$ of $P$, form the four wedges
$L v_1\wedge L v_2$, where $L$ runs through the two sphere projections
and $V_+^*,V_-^*$. Let $\tau^2$ be the sum of their squared norms. The sphere numerators
and the group numerators in the horizontal lift sum to at least
$\tau^2/2$: the squared group area after applying $P_\pm$, in the group
metric $P_\pm^{-1}$, only increases since $P_\pm\ge I$.
As $I\le C<6I$, the squared area of the lift is at most $36$.
The submersion inequality \cite{ON} gives $\Sec_G(CP)\ge\tau^2/72$.
A common zero of the first two
wedges is a mixed plane with generators $(r_1,0),(0,r_2)$ of unit length.
For $p_1=p,p_2=q$ put $n_i=r_i p_i^{-1}$ and $m_i=-p_i^{-1}r_i$.
The remaining wedges vanish precisely when, after orienting the second axis,
$n_1=n_2=n$ and $m_1=m,\ m_2=\eta m$ with $\eta=\pm1$.
Type I means $\eta=1$ and type II means $\eta=-1$.

Every such plane is tangent to a flat. Let $\gamma_i(s)=\exp(sn)p_i$.
Take group geodesics $O_\pm$ starting at the identity with velocities
$-P_+n,-m$. The horizontal surface upstairs is
\[
 (\gamma_1(\alpha),\gamma_2(\beta),
          O_+(\alpha+\beta),O_-(\alpha+\eta\beta)).
\]
The great circles have constant sphere momenta. The group
momenta $\operatorname{Ad}_{O_\pm}(P_\pm^{-1}O_\pm^{-1}O_\pm')$
are conserved by left invariance and cancel them in both directions.
Every straight parameter line is a product geodesic. Hence its projection
is totally geodesic with constant Gram matrix having diagonal
$3+\eps\kappa^2$ and off-diagonal $1+\eps\kappa^2+\eta$, where
$\kappa=U\cdot n$. Its determinant $D$ is $5+2\eps\kappa^2$ in
type I and $9+6\eps\kappa^2$ in type II.

The mixed locus is locally a product of two unit tangent bundles.
Each map $(p_i,r_i)\mapsto(n_i,m_i)$ is a submersion since
$(p_i,r_i)\mapsto(ap_i b^{-1},ar_i b^{-1})$ rotates its labels
independently by $\operatorname{Ad}_a,\operatorname{Ad}_b$.
The label constraints consequently have codimension four in the mixed locus of dimension ten. The zero set $\mathcal Z$ consists of two
disjoint compact smooth six-manifolds (simultaneous axis reversal is free).

Use the round product metric on base points and the Hilbert--Schmidt
Grassmannian metric in right Hopf coordinates. We claim
\begin{equation}\label{short:distance}
 d((p,q,P),\mathcal Z)\le40\tau\qquad (\tau\le10^{-3}).
\end{equation}
Diagonalize the first sphere projection Gram matrix on $P$, with
eigenvalues $l_1\ge l_2$. Both $l_1l_2$ and $(1-l_1)(1-l_2)$ are
at most $\tau^2$, so $l_2,1-l_1\le2\tau^2$. Rotate the resulting
orthogonal generators into their dominant factors in two orthogonal
planes. The combined length is at most $\sqrt2\arcsin(\sqrt2\tau)<4\tau$.
Each remaining wedge changes by at most $8\tau$ since
$\|\bigwedge^2 V_\pm^*\|\le2$ and the speed of the unit bivector is
the Hilbert--Schmidt plane speed. Thus on the mixed plane each
moment discrepancy has angle at most $\arcsin(9\tau)\le18\tau$
after choosing the second axis sign and $\eta$. Write $\alpha,\beta$
for the two angles. Rotating the second base point by $q\mapsto aqb^{-1}$
aligns its two labels independently. Shortest quaternion lifts give
base length at most $(\alpha+\beta)/2$; the second axis changes in
right Hopf coordinates by length $\alpha$. The resulting flag lies in
$\mathcal Z$, at total cost at most $40\tau$. The estimates include
$p=\pm q$. Along a unit normal geodesic from $\mathcal Z$ its initial
segment realizes distance, so the normal Hessian of sectional curvature is
at least $2/(72\cdot40^2)=1/57600$. At distance at least $r$ the
background curvature is at least $\min(10^{-6},r^2/1600)/72$.

\paragraph{Variation on the flats.}
The moving labels are $\operatorname{Ad}_{O_+^{-1}}n$ and
$\operatorname{Ad}_{O_-^{-1}}m$. The second is constant. For the first,
conservation of momentum gives body velocity $-P_+n$ at the moving
label and hence $n'=[P_+n,n]=-2\eps W(n)$, where
$W(n)=(U\cdot n)U\times n$. The circle itself rotates $n$ with velocity $-2U\times n$ and fixes $m$. More explicitly, put $a(\tau)=O_+(\tau)^{-1}$, $n(0)=n_0$, $\tau=\alpha+\beta$. Then $a'=an_0+\eps\kappa Ua$ and $a(\tau)=\exp(\eps\kappa\tau U)\exp(\tau n_0)$. The flat is the isotropic projected flat acted on by the circle for time $\eps\kappa(\alpha+\beta)$. Thus on label functions
$\partial_\beta=-2\eps W$, even when $U\cdot n=0$.

The flat coordinate vectors have source components $(n,0),(0,n)$.
The skew block of $T$ restricts to zero. Its other block also restricts
to zero since $\operatorname{Im}(qp^{-1})$ is parallel to $n$ on
type I and $\operatorname{Re}(qp^{-1})=0$ on type II. Indeed
$qp^{-1}$ commutes or anticommutes with $n$ according to $\eta$.
Thus the flat metric has zero variation in direction $GTG$.
The pullback of $GSG$ has only an $\alpha\alpha$ component, equal to
\[
 \sigma_+=\rho=1-n_3m_3,\qquad \sigma_-=1+n_1m_1-n_2m_2.
\]
To see this, the planes spanned by $(p,np)$ and $(q,nq)$ are the
$+1$ and $\eta$ eigenspaces, respectively, of the involution
$x\mapsto nxm$ (they coincide for $\eta=1$).
The two terms of the source contraction are the squared norms of the
projections of $e_1,e_2$ onto the respective orthogonal complements:
for unit imaginary $c$ and $p_i=p,q$ they are
$1-\langle\bar c,p_i\rangle^2-\langle\bar c,np_i\rangle^2$.
The projector formula and $\langle e_j,n e_jm\rangle
=n\cdot m-2n_jm_j$ give the displayed expressions.
For the sectional variation $L_G$ at the given flat flag, the Gauss
equation has no linear contribution from its second fundamental form.
Linearizing the induced curvature in affine flat coordinates therefore yields
\begin{equation}\label{short:drift}
 L_G(GTG)=0,\qquad
 L_G(-GSG)=\frac{\partial_\beta^2\sigma_\eta}{2D}
          =\frac{2\eps^2}{D}W^2\sigma_\eta .
\end{equation}

Equivalently, with $X=C(np,0)$ in tangent notation and $\kappa=U\cdot n$, the numerator $\partial_\beta^2\sigma_\eta$ equals $\eps^2\kappa^2(\mathcal L_Z^2(GSG))(X,X)$. Indeed the circle transports $X$ equivariantly, rotates $n$ and fixes $m$; its speed on the labels is the flat speed divided by $\eps\kappa$ when $\kappa\ne0$. At $\kappa=0$ both sides vanish.

\paragraph{The circle action.}
Simultaneous left multiplication by $\exp(sU)$ preserves $G$ by
equivariance of $C$. Along its orbit through $(1,1)$ pull back the
source matrix $CgC$. Its only varying mixed block is $\eps t$ times
the cross-product matrix of
$\operatorname{Im}((e_1+e_2)\exp(sU))$: the separator vanishes on
the diagonal and $K,S$ have only a first diagonal block. The derivative
of this vector at zero is $-(e_1+e_2)\times U=-e_1+e_2+e_3$.
Thus the circle acts nonisometrically on the final metric for $\eps t\ne0$.

\section{Two normal forms at the isotropic metric}\label{sec:short-algebra}
Write $G_0=C_0^{-1}$. Here $B_0$ denotes the minimized second coefficient of the affine perturbation $h=G_0TG_0$, plus the first variation in the direction $k=G_0KG_0$. We prove
\[
 B_0\ge \rho/20\quad({\rm I}),\qquad B_0>12\quad({\rm II}).
\]
Allow the two seed quaternions $a,b$ in $T_*$ to vary. Simultaneous left and right multiplication $(p,q)\mapsto (upv^{-1},uqv^{-1})$ sends each seed $c$ to $vcu^{-1}$ and preserves its norm. This reduces type I to $p=1$, $n=e_2$, $q=w+s e_2$ and type II to $p=1$, $n=e_2$, $q=-e_3$. Write $w=\cos\theta$, $s=\sin\theta$ in type I. In this section only, $D,E$ denote the two transverse contractions, the dot product and oriented area of the projections of $\operatorname{Im}(pa),\operatorname{Im}(pb)$ to $n^\perp$. The sum of their squared lengths is $\rho$. For the original seeds $e_1,e_2$ the projector onto the orthogonal complement of the supporting quaternion plane is $(I-L_nR_m)/2$, giving $\rho=1-n_3m_3$. In particular $|D|,|E|\le\rho/2$.

\paragraph{Two exact quadratic forms.}
Write $Q$ for the minimized affine coefficient and $H_s=G_0 T_{\rm sep}G_0$. For type I put $P=15/(9-4w^2)$, $L=(1-w^2)\partial_w^2-w\partial_w$, and $M=L-2w\partial_w-1$. Exact elimination gives
\[
 Q(h)=f\rho+ dD+s e E,\qquad
 \begin{aligned}
 10 f&=-1/4+9/(9-w^2)+LP,\\
 10 d&=6w/(9-w^2)+L(2wP-10w),\\
 10 e&=M(2P-10).
 \end{aligned}
\]
The separator has zero contribution here: it kills the flat tangents and its tangent--tangent normal derivative vanishes since $n^T P(v)n=|n\times v|^2$ vanishes to second order. The connection difference formula keeps the flat totally geodesic in this separator direction. Codazzi and the second Bianchi identity then give zero plane and base derivatives of its tangent curvature; Gauss gives zero mixed raw coefficient with the seed, since the seed's induced metric variation also vanishes. For type II the corresponding quadratic polynomial, with separator amplitude $z$, is
\begin{align*}
 Q(G_0T_*G_0+zH_s)={}&-\tfrac{347}{120}(a_1^2+b_2^2)-\tfrac45 a_1b_2
 -\tfrac{1267}{480}(a_3^2+b_0^2)-\tfrac{533}{240}a_3b_0\\
 &+\tfrac38 z(a_3-b_0)+\tfrac3{64}z^2 .
\end{align*}

Here are the inputs to the elimination so that the two identities can be verified directly. In each sphere use the chart $y\mapsto (1-|y|^2/4,y)p_0/(1+|y|^2/4)$; convert the metric to coordinate coefficients by evaluating it on the chart derivatives. Set $U=(e_2,0)$, $V=(0,e_2)$, and order the columns of $N$ as $(e_1,0),(e_3,0),(0,e_1),(0,e_3)$. Let $F$ be the sectional curvature of $G_0+u h$ on $(U+N\xi,V+N\zeta)$, using coordinate derivatives. Explicitly, at constant coordinate columns $X,Y$ and for the covector $c_{XY}$ defined by
$2c_{XY}(V)=\partial_X g(Y,V)+\partial_Y g(X,V)-\partial_V g(X,Y)$,
the numerator is
\[
 \partial_X\partial_Y g(X,Y)-\tfrac12\partial_X^2g(Y,Y)-\tfrac12\partial_Y^2g(X,X)
 +c_{XY}^Tg^{-1}c_{XY}-c_{XX}^Tg^{-1}c_{YY}.
\]
Divide by $g(X,X)g(Y,Y)-g(X,Y)^2$. The Schur coefficient is independent of the chosen transverse complement: the background Hessian kills tangent directions to the zero set, and the slope does also since the first variation vanishes there. In type I take $y'=(\xi,\zeta)$ at the fixed base for $s\ne0$. A vertical tangent to the zero set must preserve the common axis parallel to $\operatorname{Im}(qp^{-1})$, so these eight variables are transverse. In type II also vary $p_0$ by the above chart along $-r e_3$ before computing the curvature; take $y'=(r,\xi,\zeta)$ omitting $\zeta_3$. The background Hessian on this slice has determinant $8388608/20503125$; the eight plane tilts at fixed base alone have rank seven. Here one can check the minimizing slope without inverting an eight-by-eight matrix. With $d_*=a_3-b_0$, the solution of $F_{y'y'}x=F_{y'u}$ is
\[
 \left(\tfrac{91}{32}d_*,\ \tfrac{5z-119d_*}{32},\
 3a_1-\tfrac58 b_2,\ 2a_3+4b_0,\ -\tfrac12 b_2,\
 4a_3+2b_0,\ -\tfrac12 a_1,\ 3b_2-\tfrac58 a_1\right)^T .
\]
For example, with only $z=1$, the slope $F_{y'u}$ is $(1,1,0,\ldots,0)^T/9$, the solution has just one entry $5/32$, and the fixed-flag coefficient is $1/18$. Minimizing gives $1/18-5/576=3/64$. Substitution at $u=y'=0$ into
\[
 Q=\tfrac12\big(F_{uu}-F_{uy'}F_{y'y'}^{-1}F_{y'u}\big)
\]
yields the displayed forms. In type I the surviving four slots $(a_1,a_3,b_1,b_3)$ have diagonal entries $f$ and upper right block $\tfrac12\left(\begin{smallmatrix}d&-s e\\s e&d\end{smallmatrix}\right)$. Continuity of the inverse normal Hessian on the full normal bundle extends the identity to $w=\pm1$. The two accompanying coordinate programs perform this elimination exactly for every polarized entry, over $\mathbb Q(w)[s]/(s^2-1+w^2)$ and $\mathbb Q$ respectively. A second calculation uses the global Killing-frame formula in Appendix~\ref{sec:frame-formula}. The two calculations share the metric and transverse coordinates and implement different curvature formulas. Appendix~\ref{sec:two} reduces the type-I elimination to two real two-by-two matrices.

\paragraph{A scalar estimate by Fourier series.}
At $\eps=0$, applying $C_0$ to $(0,n)$ gives sphere velocities $((1+\eta)n,3n)$ in Hopf components. The induced variation $k$ has only an $\alpha\alpha$ component. On type I it equals $F_s\rho+F_dD+sF_e E$, where $\partial_\beta\theta=1$, $D,E,\rho$ are constant on the flat, and its squared area is five. The linearized Gauss formula therefore subtracts $(LF_s\rho+LF_d D+s MF_e E)/10$ from $Q$. Here $L$ differentiates $\cos(j\theta)$ twice, and $s M U_j(w)=-(j+1)^2\sin((j+1)\theta)$.

For clarity one may estimate the thirteen rational coefficients directly. Set
$R=(7-3\sqrt5)/2$, $l=3-2\sqrt2$, $\mu=(3\sqrt2-1)/40$.
Consider the infinite coefficient lists
\[
\begin{aligned}
 S_j&=2\sqrt5 R^j-3l^{2j}/(4\sqrt2 j^2), &&j\ge1,\\
 D_j&=2\sqrt5(1+R)R^j-3\sqrt2 l^{2j+1}/(2j+1)^2-10\,\mathbf1_{j=0}, &&j\ge0,\\
 E_j&=2\sqrt5(1-R)R^j-10\,\mathbf1_{j=0}, &&j\ge0.
\end{aligned}
\]
In the bases $T_{2j},T_{2j+1},U_{2j}$ they give exact residuals $(\mu,0,0)$ for the coefficients of $(\rho,D,sE)$. Indeed expand $P=\sqrt5(1+2\sum_{j\ge1}R^j\cos(2j\theta))$ and $(3-w)^{-1}=(1+2\sum_{j\ge1}l^j\cos(j\theta))/\sqrt8$. The even and odd parts of the latter are $3/(9-w^2)$ and $w/(9-w^2)$; $2T_{2j}=U_{2j}-U_{2j-2}$ for $j\ge1$. Inserting these series in the three expressions for $10f,10d,10e$ proves the assertion by differentiation.

The metric retains $j=1,\dots,4$ in $S$, $j=0,\dots,3$ in $D$, and $j=0,\dots,4$ in $E$, with coefficient errors below $10^{-5}$. This last bound follows by substituting $1414213562<10^9\sqrt2<1414213563$ and $2236067977<10^9\sqrt5<2236067978$ in the three lists. For the remaining terms, $l^2<R<3/20$ gives respective coefficient majorants $c(3/20)^j$ with $c=9/2,26/5,9/2$. After multiplication by the squared frequency $k^2$ the ratio of consecutive majorants is at most $(3/20)(11/9)^2<1/4$. Thus in absolute value the errors in the three coefficients of $(\rho,D,E)$ are bounded by
\[
 \frac{1}{10}\left(10^{-5}\sum_{\rm retained}k^2+
           \tfrac43 c(3/20)^{j_0}k_0^2\right)
  < \begin{cases}1/200 &(j_0,k_0)=(5,10),\\
                  3/100 &(j_0,k_0)=(4,9),\\
                  3/500 &(j_0,k_0)=(5,11).
    \end{cases}
\]
Here $k=2j,2j+1,2j+1$, respectively. Since $\mu>2/25$ and $|D|,|E|\le\rho/2$, the remaining coefficient is at least $(2/25-1/200-(3/100+3/500)/2)\rho>\rho/20$ for $\rho>0$, with equality of both sides to zero at $\rho=0$.

On type II the two circle speeds in the $\beta$ direction are zero and three, and the squared area is nine. The $F_s$ part of the induced $\alpha\alpha$ entry is constant, $F_d(0)=0$, and the $F_e$ part rotates sinusoidally at speed three. Thus $|L_{G_0}k|\le |F_e(0)|/2=166661/50000$. The pure seed matrix in the displayed form has absolute row sums at most $15/4$. Since $|a|=|b|=1$ and $z=32$, we get $B_0\ge48-24-15/2-166661/50000>12$.

\section{The circle term and the passage to all planes}\label{sec:short-closure}
Write $B_0$ for the reduced isotropic coefficient from the preceding calculation. On the two families it satisfies $B_0\ge(1-n_3m_3)/20$ and $B_0>12$, respectively. Write $W=(U\cdot n)U\times n$ as a vector field on the first label. If $n=(x,y,z)$ and $h=m_3$, then
\[
 W^2n=(x+z)^2\big[(x+z)U-2n\big],\qquad W^2(1-zh)=h(x+z)^2(z-x).
\]
In the normalized coefficient $J_0=B_0+W^2\sigma_\eta/(16D_0)$ this yields on type I
\[
 80J_0\ge4-h\{4z-(x+z)^2(z-x)\}.
\]
Set $l=(x+z)/\sqrt2$, $j=(z-x)/\sqrt2$. The expression in braces is $2\sqrt2[l+(1-l^2)j]$, of absolute value at most
$2\sqrt2(|l|+1-l^2)\le5/\sqrt2$. Thus $J_0\ge(4-5/\sqrt2)/80>1/200$.
At the poles $n=m=\pm e_3$ the entire gain is the circle term $1/80$.
On type II, $\|W^2n\|\le4$ since $(x+z)U-2n$ is minus twice the projection of $n$ on $U^\perp$. Hence $J_0>12-1/36$.

Both constructions use the following minimization on the bundle of points and planes. In the statement we write $v=t/\eps$, so the parameter at which we evaluate the variation is $s=\eps^2v$.

\begin{lemma}\label{lem:weighted}
Let $X$ be a compact Riemannian manifold and $\mathcal Z$ a compact embedded submanifold. Let $F(x,s;\eps,v)$ be smooth for parameters near zero. Assume $F(\cdot,0;\eps,v)\ge0$ with zero set $\mathcal Z$, and assume that its normal Hessian at $\eps=v=0$ is positive definite. Suppose on $\mathcal Z$ that
\[
 F_s(z,0;\eps,v)=\eps^2v\,D(z;\eps,v)
\]
with $D$ continuous. With $y$ denoting normal exponential coordinates at $z$, put $H=F_{yy}$ and
\[
 J(z)=D(z;0,0)+\tfrac12(F_{ss}-F_{sy}H^{-1}F_{ys})(z,0;0,0),
\]
where the derivatives are taken at the central flag and zero parameters. Then
\[
 \lim_{(\eps,v)\to(0,0),\ \eps^2v\ne0}
 \frac{\min_{x\in X}F(x,\eps^2v;\eps,v)}{(\eps^2v)^2}
 =\min_{z\in\mathcal Z}J(z).
\]
\end{lemma}
\begin{proof}
On a small normal disk at $z$, solve $F_y=0$ for $y=y(s)$ by the implicit function theorem at $y(0)=0$, with $z,\eps,v$ as parameters. Compactness gives a common disk radius and parameter neighborhood, and the positive normal Hessian gives strict convexity throughout each disk. For its minimum $m(s)=F(y(s),s;\eps,v)$ one has $m(0)=0$, $m'(0)=\eps^2vD$ and $m''(0)=F_{ss}-F_{sy}F_{yy}^{-1}F_{ys}$ at the current parameters. Taylor's formula with $s=\eps^2v$ gives $m(s)/s^2=J(z)+o(1)$ uniformly in $z$. These disks cover a tubular neighborhood. On its compact complement the zero-parameter minimum is positive and remains bounded away from zero by continuity. Taking the minimum over $z$ proves the limit.
\end{proof}

For the circle metric, take $X=\Gr_2(TM)$ in source coordinates and let $F$ be the sectional function on the transported plane $CP$ of
\[
 G+sG(T-vS/32)G+s^2GKG .
\]
At $s=\eps^2v=\eps t$ this is exactly $\widehat g_{\eps,t}$. Equation~\eqref{short:drift} gives $D=W^2\sigma_\eta/(16D_\eps)$ in the lemma, where $D_\eps$ is the flat Gram determinant. At $\eps=v=0$ the minimized second coefficient equals $B_0$. Thus $J=J_0>1/200$ on both zero families, and the lemma gives $\min\Sec\ge(\eps t)^2/800$ for $0<\eps\le E$, $0<|t|\le c\eps$ and some $E,c>0$. Appendix~\ref{sec:short-remainder} gives the values in Theorem~\ref{thm:circle}.

The difference between fixed and moving planes is visible at a single flag. Take $n=m=e_3$, $p=e_1$, $q=(3+4e_3)p/5$ and $\eps=1/100$. In the affine direction $GTG$ the fixed-plane second coefficient is $120251/100621281600$, while its minimum over normal displacements is $-14687910674933/301533806996352000$. Including the full quadratic correction gives $1/82<J_\eps<1/81$ at that flag. The supplementary calculation \nolinkurl{circle_schur.py} evaluates both coefficients over the rationals.

\section{Varying the inertia on both group factors}\label{sec:two-sided}\label{sec:positivity}

Set $A(x,y,z)=(z,0,x)$, $P_\eps=I+\eps A$ and give both group factors inverse inertia $P_\eps$. Keep the same three source matrices $T,K,S$ and put
\begin{equation}\label{eq:ourmetric}
 \begin{aligned}
 C_\eps&=I+V_+P_\eps V_+^*+V_-P_\eps V_-^*,\qquad G_\eps=C_\eps^{-1},\\
 g_{\eps,t}&=G_\eps+G_\eps\{\eps tT+t^2(\eps^2K-S/32)\}G_\eps .
 \end{aligned}
\end{equation}
The isotropic limit and its two normal forms are shared with the single-circle construction. Here both labels move on a background flat. Their velocities have the same relative sign on the first family and opposite signs on the second.

\begin{theorem}\label{thm:main}
Throughout $0<\eps\le2^{-20000}$ and $0<|t|\le2^{-18000}\eps$, the metric \eqref{eq:ourmetric} has minimum sectional curvature at least $\eps^2t^2/320$.
\end{theorem}

\begin{proposition}\label{prop:zero}
For $|\eps|\le1/100$, transport by $P\mapsto C_\eps P$ identifies the zero set with the two smooth compact source families of Section~\ref{short:geom}. The normal Hessian of sectional curvature is uniformly positive there.
\end{proposition}
\begin{proof}
The horizontal lift in Section~\ref{short:geom} uses $-P_\eps V_\pm^*v$ for both group components. Both factors have positive curvature in the indicated range by the principal-curvature estimate in Appendix~\ref{app:range}. The horizontal curvature numerator bounds below a positive multiple of the sum of squares of the same four source wedges, since $P_\eps$ is uniformly invertible. At any common zero the two great circles and group geodesics give the same horizontal product surface: each geodesic conserves its own spatial momentum for the new inertia. Its Gram matrix has diagonal $1+u+v$ and off-diagonal $u+\eta v$, with $u=n^TP_\eps n$ and $v=m^TP_\eps m$. Denote its determinant by $D_\eps$. The joint zero set and the distance estimate in \eqref{short:distance} involve only the unweighted wedges, so twice differentiating the squared-distance lower bound in a unit normal direction proves the Hessian assertion. For the constants in Appendix~\ref{app:range}, the round Sasaki norm on either unit tangent bundle gives
\[
 |\dot n|^2+|\dot m|^2=2(|Y|^2+|n\times X|^2),
 \qquad \dot p=Xp,\quad \nabla_{\dot p}r=Yp .
\]
Indeed the two derivatives have the norms of $Y\pm n\times X$ by differentiating $rp^{-1}$ and $-p^{-1}r$.
\end{proof}

Write $h_\eps=G_\eps T G_\eps$, $k_\eps=G_\eps K G_\eps$ and $\Theta_\eps=G_\eps S G_\eps$. Denote sectional first variation by $L_\eps$ and minimized affine second variation by $Q_\eps$. On each zero flag $L_\eps h_\eps=0$ by the same vanishing of the restriction of $T$. Put $W(l)=(Al)\times l$ and $U_\eta=W_n+\eta W_m$ on label functions. In the two flat parameters the group times are $\alpha+\beta$ and $\alpha+\eta\beta$. The body velocities $-P_\eps n,-P_\eps m$ now give $\partial_\beta=-2\eps U_\eta$. The only possibly nonzero entry of the restricted potential remains $(\Theta_\eps)_{\alpha\alpha}=\sigma_\eta$. In particular, if $L=\operatorname{span}\{p,np\}$ and $\phi_c(p)=\operatorname{Im}(pc)$, for a unit quaternion $c$ one has
\begin{equation}\label{eq:var-projection}
 |\phi_c(p)|^2-(n\cdot\phi_c(p))^2
 =1-\langle\bar c,p\rangle^2-\langle\bar c,np\rangle^2
 =|\operatorname{proj}_{L^\perp}\bar c|^2 .
\end{equation}
Thus on the two families the flat Gauss variation reads
\begin{equation}\label{eq:var-drift}
 L_\eps(-\Theta_\eps)=\frac{\partial_\beta^2\sigma_\eta}{2D_\eps}
 =\eps^2 F_\eps,\qquad F_\eps=\frac{2U_\eta^2\sigma_\eta}{D_\eps}.
\end{equation}
The numerator in $F_\eps$ depends only on the labels. In the notation
$B_\eps=Q_\eps(h_\eps)+L_\eps k_\eps$, the limiting normalized coefficient is $B_0+F_0/32$.

\paragraph{The limiting gap.}
Recall the isotropic type-I identity with $D,E$ the transverse dot product and oriented area. Write $L_D=(1-w^2)\partial_w^2-w\partial_w$ and $L_E=L_D-2w\partial_w-1$; for use with the alternative correctors in Appendix~\ref{app:variants}, denote the three uncorrected coefficients from the isotropic calculation by $f(w^2),2wd_0(w^2),2e(w^2)$, respectively. Define scalar functions
\begin{equation}\label{eq:var-residual}
 \begin{gathered}
 B_0=A_1\rho+B_1D+\sin\theta\,C_1E,\\
 A_1=f(w^2)-L_DF_s/10,\quad B_1=2wd_0(w^2)-L_DF_d/10,\quad
 C_1=2e(w^2)-L_EF_e/10 .
 \end{gathered}
\end{equation}
On type II the $\beta$ direction fixes $p$ and rotates the vector part $v$ of $qp^{-1}$ at speed three. The restricted $F_s(0)$ term is constant, $F_d(0)=0$ and $D_0=9$, so
\begin{equation}\label{eq:var-II-k}
 L_0 k_0=\tfrac12 F_e(0)\langle v,\phi_{e_1}(p)\times\phi_{e_2}(p)\rangle.
\end{equation}
The type-II normal form already gives $B_0>12$.
Let $u_1,u_2$ denote the transverse parameter vectors. Their inner product
$D$ and oriented area $E$ satisfy $D^2+E^2=|u_1|^2|u_2|^2$, and
$2|u_1||u_2|\le\rho$. Hence
\[
 B_0\ge\lambda(w)\rho,\qquad
 \lambda(w)=A_1(w)-\tfrac12\sqrt{B_1(w)^2+(1-w^2)C_1(w)^2}.
\]
We claim that, with $a=5231/80000$,
\begin{equation}\label{eq:type-I-seed-gap}
 B_0\ge a\rho\qquad\text{on } \mathcal Z_{\mathrm I}.
\end{equation}
Put $x=w^2$ and $d(x)=(9-x)(9-4x)^3$. Substitution of $F_s,F_d,F_e$ shows that
\[
 p(x)=\frac{d(x)}{1-x}
 \left(4(A_1(w)-a)^2-B_1(w)^2-(1-x)C_1(w)^2\right)
\]
extends to a polynomial of degree twelve in $x$. Write $p(x)=\sum_{j=0}^{12}p_jx^j$.
Its Bernstein coefficients of degree $53$ on $[0,1]$ satisfy
\[
 b_i=\sum_{j=0}^{\min(i,12)}
       \frac{\binom ij}{\binom{53}j}\,p_j,\qquad
 \min_{0\le i\le53} b_i=b_{34}
   =\frac{354784029894336327829}{5604687725000000000000}>0.
\]
The supplementary program \nolinkurl{spectral_gap.py} verifies the polynomial
division and the displayed finite sum over the rationals. The Bernstein
basis is nonnegative and sums to one. Since $d>0$, the expression in
parentheses is strictly positive for $|w|<1$.
The value $A_1(0)=563761/6750000>a$ selects the positive square root throughout
that interval. Continuity gives $\lambda\ge a$ at the endpoints as well,
which proves \eqref{eq:type-I-seed-gap}.

Write $n=(x_1,y,z)$ and $m=(x_2,Y,Z_3)$. Set $c=zZ_3$, so $\rho=1-c$.
By \eqref{eq:var-drift}, $F_0=(2/5)U_+^2\rho$. Since
$W(n)=(-x_1y,x_1^2-z^2,yz)$, differentiation yields
\[
 F_0/32=c(z^2+Z_3^2-1-yY)/40 .
\]
For $c\ge0$ we have $z^2+Z_3^2\ge2c$ and $c+yY\le1$. Therefore
\[
 B_0+F_0/32\ge a(1-c)+c(3c-2)/40
 \ge a-\tfrac{10}{3}(a+1/20)^2 .
\]
For $c\le0$ the sphere equations give
$2-z^2-Z_3^2+yY=x_1^2+x_2^2+y^2+Y^2+yY\ge0$.
Thus $B_0+F_0/32\ge a(1-c)+c/40\ge a$. Combining the two cases gives
\begin{equation}\label{eq:type-I-sharp-gap}
 B_0+F_0/32\ \ge\ \frac{13444213}{640000000}>\frac1{48}
 \qquad\text{on }\mathcal Z_{\mathrm I}.
\end{equation}

On type II, $|W|\le1$ and $|dW|\le2$ on the sphere. Differentiating $\sigma_-=1+n^T\operatorname{diag}(1,-1,0)m$ twice gives $|U_-^2\sigma_-|\le2+2+2$. Hence $|F_0|/32\le1/24$. Together the estimates give $B_0+F_0/32\ge1/60$ on the entire zero set.

\paragraph{The action derivatives at the poles.}
Let $Z^\pm_j=V_\pm e_j$, $\xi=(np,0)$ and $X=C_\eps\xi$.
Use the round metric to identify $\xi$ with a covector. Define
$\delta^\pm\in\R^3$ by
$\delta^\pm_j=(\mathcal L_{Z^\pm_j}G_\eps)(X,X)$.
These derivatives recover both moment velocities. In fact,
\begin{equation}\label{eq:action-defect}
 \delta^+=-4\eps W(n),\qquad \delta^-=-4\eps W(m).
\end{equation}
To see this, let $J_u v=u\times v$. The two actions commute and
$[V_\pm u,V_\pm v]=2V_\pm J_u v$.
These fields preserve the round metric, so differentiating the cometric gives
$\mathcal L_{V_\pm u}C_\eps=V_\pm[2J_u,P_\eps]V_\pm^*$.
The two adjoints send $\xi$ to $n$ and $m$, respectively.
For either moment $l$ one has
$\langle l,[2J_u,P_\eps]l\rangle=4\eps\langle u,W(l)\rangle$.
Differentiating $G_\eps=C_\eps^{-1}$ supplies the minus sign
in \eqref{eq:action-defect}.

On type I the locus $\rho=0$ consists of the two oriented choices
$n=m=e_3$ and $n=m=-e_3$. At either point $d\rho=0$ and
$\operatorname{Hess}\rho$ on $S^2\times S^2$ is its product metric.
Indeed the height function $n_3$ on the unit sphere has Hessian
$-n_3g_{S^2}$. The moment velocities in the $\beta$ direction are
$\delta^+/2,\delta^-/2$. Consequently \eqref{eq:var-drift} gives
\begin{equation}\label{eq:pole-restoration}
 L_{G_\eps}(-\Theta_\eps/32)
  =\frac{|\delta^+|^2+|\delta^-|^2}{256D_\eps}
  =\frac{\eps^2}{40}
  \qquad(\rho=0).
\end{equation}
Here $D_\eps=5$ and $|W(\pm e_3)|=1$.
The two transverse vectors in \eqref{eq:var-residual} both vanish
at these flags. Thus $1/40$ is the entire limiting coefficient
after normal minimization and division by $\eps^2t^2$.

\begin{proof}[Proof of Theorem~\ref{thm:main}]
Apply Lemma~\ref{lem:weighted} to the affine plus quadratic family
$G_\eps+s(h_\eps-v\Theta_\eps/32)+s^2 k_\eps$, with
$v=t/\eps$ and $s=\eps t$. The derivative at zero on a flat is
$\eps^2v F_\eps/32$ by \eqref{eq:var-drift}; the limiting minimized second coefficient at $v=0$ is $B_0$. The lemma therefore gives the lower bound $\eps^2t^2/320$ for sufficiently small $\eps$ and $|v|$. For the stated rectangle, write $H_\eps$ for the background normal Hessian, $\ell_\eps$ for the normal gradient of $L_\eps h_\eps$, and $A_\eps$ for the fixed-flag affine second coefficient. The retained Taylor polynomial is
\[
 P_\eps(y,t)=\tfrac12H_\eps[y,y]+\eps t\,\ell_\eps[y]
 +\eps^2t^2(A_\eps+L_\eps k_\eps+F_\eps/32).
\]
Its normal minimum is $\eps^2t^2(B_\eps+F_\eps/32)$.
Appendix~\ref{app:range} proves $B_\eps+F_\eps/32\ge1/160$ throughout the indicated interval and bounds the normalized remainder at the normal minimizer by $2^{-1000}$. Its complementary distance estimate covers the remaining planes and its uniform matrix bound gives positive definiteness.
\end{proof}

\section{Separation from the Guo--Fang--Lu perturbation family}
\label{sec:comparison-gfl}

Let $b_\tau$ denote the background in equation (3.2) of
Guo--Fang--Lu \cite{GFL}. We use $\tau$ for its Cheeger
parameter and $s$ for the small parameter in their final perturbation
(3.27). In left frames on the two unit quaternion spheres its cometric is
\[
 C_\tau=
 \begin{pmatrix} aI&bI+cR\\ bI+cR^T&aI\end{pmatrix},
 \qquad R=\operatorname{Ad}_{p^{-1}q},\quad
 a=2/3+\tau,\quad b=1/3,\quad c=\tau.
\]
At $\varepsilon=t=0$ our cometric in right frames has diagonal blocks
$3I$ and upper off-diagonal block
$I+\operatorname{Ad}_p\operatorname{Ad}_q^T$. Changing to left
frames conjugates this matrix by
$\operatorname{diag}(\operatorname{Ad}_p,\operatorname{Ad}_q)$
(the transpose acts on the left). The resulting matrix is $3C_{1/3}$,
so our limiting metric is $b_{1/3}/3$. The limiting metric in their
equation (3.27), with their chosen coefficients held fixed, is $b_{3/10}$.

\begin{proposition}
For all sufficiently small parameters, the normalized metrics of Theorems~\ref{thm:circle} and~\ref{thm:main} lie at a positive Gromov--Hausdorff distance from the normalized metrics of the specified Guo--Fang--Lu family, uniformly in the three families.

\end{proposition}
\begin{proof}
We first construct an intrinsic real number for each $b_\tau$, $\tau>0$.
For a point $x$ write $Z_x$ for its set of unoriented zero-curvature
tangent planes. For these backgrounds the set of points at which
$Z_x$ has dimension two is
\[
 D_+\sqcup D_-,\qquad D_\pm=\{(p,\pm p):p\in S^3\}.
\]
Indeed $C_\tau$ is the sum of the round product cometric $I/3$
and the two action cometrics with weights $b,c$. It is the quotient
of the round product of scale $3$ with two bi-invariant group factors
of scales $b^{-1},c^{-1}$. The zero-plane criterion of
Section~\ref{short:geom} applies for each positive choice of these scales:
vanishing of the sphere wedges forces a mixed source plane, and vanishing
of the group wedges aligns both pairs of moments. Conversely, the
horizontal flat built from the two great circles and the two group
geodesics realizes every such plane. The weights are scalar, so these
group geodesics are one-parameter subgroups. In left frames the two
source axes are therefore one common projective axis $[u]$, subject to
$Ru=\pm u$ for the other pair of moments.

For fixed $(p,q)$ the mixed plane determines the projective axis
$[u]$ uniquely, and the invertible flag map $P\mapsto C_\tau P$
preserves the dimension of this fiber. If $R=I$ every axis occurs,
giving $\mathbb{RP}^2$. If $R$ is a half-turn the admissible axes form
one point and a disjoint $\mathbb{RP}^1$. For other nonidentity
rotations only the rotation axis occurs. Since
$R=I$ exactly when $p^{-1}q=\pm1$, this proves the assertion.
The two components have equal induced volume: multiplication of the
second quaternion by $-1$ preserves the cometric and interchanges them.
Consequently
\[
 J(\tau)=\frac{\operatorname{Vol}_{b_\tau}(D_+)^2}
                 {\operatorname{Vol}_{b_\tau}(S^3\times S^3)}
\]
is intrinsic and invariant under homothety, including transformations
that interchange the two components. The exponents agree because
each component has dimension three and the product has dimension six.

Put $v=1+2\tau$ and $V=\operatorname{Vol}(S^3_{\mathrm{unit}})$.
At either component, $R=I$ and tangent pairs in left frames are
$(X,X)$. The corresponding cometric eigenvalue is $a+b+c=v$, so
the induced metric under $p\mapsto(p,\pm p)$ is $2/v$ times the
unit round metric. This gives squared volume $V^2(2/v)^3$.
Write $p^{-1}q=\cos\theta+u\sin\theta$. The rotation $R$ has rotation
angle $2\theta$ up to sign, so the squared singular values of $bI+cR$
are $(b+c)^2$ on the axis and
$(b+c)^2-4bc\sin^2\theta$ on its orthogonal complement.
With $d=a^2-(b+c)^2=v/3$ we obtain
\[
 \det C_\tau=d(d+4bc\sin^2\theta)^2 .
\]
Relative to product round measure the metric density is the inverse
square root of this determinant. For normalized Haar measure the
polar-angle density of $p^{-1}q$ is $2\sin^2\theta/\pi$ on $[0,\pi]$.
Set $h=4bc/d=4\tau/v$ and $z=\sqrt{1+h}$. Then
\[
 \operatorname{Vol}_{b_\tau}(S^3\times S^3)
 =V^2 d^{-3/2}\frac{2}{\pi}\int_0^\pi
       \frac{\sin^2\theta}{1+h\sin^2\theta}\,d\theta
 = V^2 d^{-3/2}\frac{2}{z(1+z)} .
\]
For the last equality, write the integrand as
$h^{-1}(1-(1+h\sin^2\theta)^{-1})$ and substitute
$y=\tan\theta$ on $[0,\pi/2]$ to get the remaining integral
$\pi/(2z)$ on that half interval. Hence
\[
 J(\tau)=\frac{4 z(1+z)}{(3v)^{3/2}},\qquad
 \frac{J'(\tau)}{J(\tau)}
 =-\frac{3}{v}+\frac{4}{v^2}\frac{1+2z}{2z^2(1+z)}<0.
\]
Indeed $(1+2z)/(2z^2(1+z))\le3/4$ for $z\ge1$, since
$3z^2(1+z)-2(1+2z)=(z-1)(3z^2+6z+2)$. Also $v>1$.
This proves $J(1/3)<J(3/10)$ and excludes homothety of the limiting
backgrounds.

Finally normalize any six-dimensional metric by
$N(g)=\operatorname{Vol}(g)^{-1/3}g$. The compact metric spaces
associated with the two normalized backgrounds have strictly positive
Gromov--Hausdorff distance $\delta$, since distance zero would give
a metric-space isometry and hence a smooth Riemannian isometry \cite[Chapter~7]{BBI}, \cite{MS}.
Our two cometrics tend to the same $C_0$ as $\eps\to0$, and the source perturbations tend to zero with $(\eps,t)$. Both metric families therefore converge uniformly as tensors to $b_{1/3}/3$. The Guo--Fang--Lu metrics converge to $b_{3/10}$ as $s\to0$. Volume normalization preserves these limits after applying $N$. Uniform bilinear-form comparison with each positive limit gives uniform convergence of distances by comparison of curve lengths. For sufficiently small parameters each normalized metric lies within $\delta/3$ of its own limiting space. The triangle inequality gives a separation of at least $\delta/3$ between either of our families and the specified Guo--Fang--Lu family.
This proves Theorem~\ref{thm:separate}.
\end{proof}

The comparison concerns the background parameter $3/10$ and the perturbation coefficients fixed in (3.27) of \cite{GFL}. The separating neighborhoods are existential; the explicit endpoints in the curvature estimates would require a separate numerical estimate of their size to infer separation there.

\subsection{An intrinsic effect of anisotropy}
The preceding separation argument uses the two chosen limiting parameters. The change of inertia also has an intrinsic effect at fixed background parameter.

\begin{proposition}\label{prop:nonround}
For all sufficiently small nonzero $\eps$, $G_\eps$ is not homothetic to any of the scalar backgrounds $b_\tau$, $\tau>0$.
\end{proposition}
\begin{proof}
The dimensions of the zero-plane fibers are unchanged by the invertible source-plane map $P\mapsto C_\eps P$ in Section~\ref{sec:two-sided}. Thus $D_+\sqcup D_-$ is intrinsic for $G_\eps$ as well. Identify either component with $S^3$ by projection onto the first factor. On the diagonal subspace of frame coefficients the cometric acts as $I+2P_\eps+2\ad_p P_\eps\ad_p^T$. Consequently its induced metric, multiplied by $5/2$, has right-frame matrix
\[
 d_\eps=5(I+2P_\eps+2\ad_p P_\eps\ad_p^T)^{-1}
 =I-\tfrac25\eps(A+\ad_p A\ad_p^T)+O(\eps^2).
\]
The remainder is smooth in all variables. At $\eps=0$ this is the unit round metric. The first summand of its variation is right-invariant and the second left-invariant. Consider the trace-free Ricci endomorphism at the identity. For a one-sided invariant metric with principal metric entries $I_i=1+s a_i$, the eigenvalues of its Ricci endomorphism are
\[
 \frac{2(I_i^2-(I_j-I_k)^2)}{I_1 I_2 I_3},\qquad (i,j,k)\ \text{cyclic},
\]
by the three-dimensional curvature formula \cite{Mil}. If $\sum_i a_i=0$, their first derivatives are $4a_i$. Inversion interchanges the two choices of side and its differential at the identity is $-I$, so their linearized Ricci endomorphisms there agree. By linearity the trace-free Ricci endomorphism of $d_\eps$ at the identity is $-(16/5)\eps A+O(\eps^2)$. It is nonzero for every sufficiently small nonzero $\eps$. For every $b_\tau$ both distinguished components are round. An ambient homothety would restrict to a homothety of the induced metrics on these components, which is impossible.
\end{proof}

\appendix
\section{Two real matrices for type I}\label{sec:two}
For a regular type-I flag the normal minimization admits explicit solutions. Work with the curvature numerator of the affine path, with the planes and coordinate order used for the isotropic calculation. Write $H$ for its tilt Hessian, $B$ for the matrix of mixed tilt--seed derivatives and $A$ for the matrix of its raw quadratic seed coefficient. The background curvature and its flag derivative vanish, and the first affine curvature derivative vanishes on the flat. The coordinate plane has squared area $1/5$. Thus the sectional coefficient matrix is $5(A-B^TH^{-1}B/2)$.

Put $D=9-4w^2$, $L=25D^3$, $z=w+is$, where $s^2=1-w^2$ and $i^2=-1$. Pair adjacent real tilt coordinates as $x_1+ix_2,\dots,x_7+ix_8$, then multiply components two and four by $\bar z$. In these variables $LH$ has diagonal $(a,d,d,a)$, and its first three strict-upper rows are $(b,c,e),(f,c),(b)$, where
\[
\begin{aligned}
a&=16(86w^4+333w^2+81),&d&=6(16w^4+948w^2+1161),\\
b&=-16w(4w^4+162w^2+459),&c&=8(8w^4+999w^2+243),\\
e&=64w(w^4-72w^2-54),&f&=4w(16w^4-252w^2-2889).
\end{aligned}
\]
This real symmetric matrix commutes with reversal of the four components. For $k=\pm1$, write $v^{(k)}=(v_1+kv_4,v_2+kv_3)^T$. Its block in these variables and its determinant are
\[
 M_k=\begin{pmatrix} a+ke&b+kc\\b+kc&d+kf \end{pmatrix},\qquad
 \det M_k=800(3-kw)(1-kw)(3-2kw)D^3.
\]
Hence both blocks are invertible throughout $|w|<1$. If the seed is $a=e_1,b=0$, the solution of $Hx=B_{a_1}$ is
\[
 x^{(k)}=\begin{pmatrix}
 \displaystyle\frac{ks(4w^2-58kw+39)}{40(w-3k)(w-k)}-i\\[5pt]
 \displaystyle-\frac{9s(w-k)}{10(w-3k)}-iw
 \end{pmatrix}.
\]
For the $b_1$ slot take $k\overline{x^{(k)}}$. For the $a_3,b_3$ slots multiply the respective columns by $i$; the other columns vanish. Indeed multiplying each column by $M_k$ gives $(LB_j)^{(k)}$ from the mixed curvature derivatives. If $X_k$ collects these solution columns, preservation of the real inner product by the phase change gives the sectional matrix as
\[
 5A-\frac5{4L}\sum_{k=\pm1}\operatorname{Re}(X_k^* M_k X_k).
\]
This calculation reduces the type-I Schur elimination to multiplication of two-row matrices. The input jets $A,B,H$ still come from the curvature formula. Their numerators and normalizations are printed in \texttt{type\_I\_jets.json}; \texttt{two\_by\_two.py} checks the displayed solutions against all mixed derivatives and the resulting matrix against the separate coordinate calculation. The endpoint flags $w=\pm1$ follow by continuity of the inverse on the full normal bundle, as in Section~\ref{sec:short-algebra}.

\section{An explicit range for the circle deformation}\label{sec:short-remainder}
Here is a quantitative version of the normal minimization. It uses only three derivatives of the sectional function. Write $a=\eps t$, $b=t^2$, and let $\Phi(y,\eps,a,k,s)$ be the sectional curvature of $A=G+G(aT+kK-sS)G$ on the plane obtained by multiplying the source columns by $C$. Use product exponential coordinates $y$ for the point and source plane in the right Hopf trivialization. Put $f(y,a,b)=\Phi(y,\eps,a,\eps^2 b,b/32)$.

\paragraph{A derivative bound.}
Put $R=2^{-100}$, $M=2^{1024}$. In a complex polydisk of radius $R$ centered at any real flag, $0\le\eps_c\le1/100$ and zero source parameters, both functions have modulus less than $2^{400}$. We give the details to control derivatives uniformly at the exceptional flags as well. All transposes are bilinear, quaternionic conjugation is complex linear, and norms are Hermitian. Allow two additional ordered Hopf flows of complex times of modulus $<R$. Quaternion multiplication satisfies $|pq|\le2|p||q|$ by the Frobenius norm of left multiplication. The base exponential, the two flows, and the skew-block Grassmannian exponential consequently change each quaternion and each orthonormal source column by less than $\delta=2^{10}R$: the entire coordinate vector has norm at most $\sqrt{14}R$, the sum of the base generator norms including both flows is at most $2(\sqrt{14}+2)R$, and $\|\exp L-I\|\le e^{\|L\|}-1$. The same bounds hold on any orthonormal normal slice.

Expanding the two conjugations $p\xi\bar p$, $q\xi\bar q$ gives $\|\Delta V_-\|<32\delta$. From $1\le C_*\le6$ at the real center and $|Z|=2$ one gets $\|\Delta C\|<2^{19}R$, $\|\Delta G\|<2^{20}R$ by inversion. The relative quaternion differs from its real center by at most $6\delta$. Thus all vector inputs to the source blocks have norm below two, as does $|w|$. Using $|x\times y|\le2|x||y|$, the three blocks in $K$ have norms at most $32$. The Chebyshev recurrence bounds the polynomials of both kinds by $5^j$ at degree $j\le8$, and each coefficient list has absolute sum below eight. Hence
\[
 \|T\|<2^{12},\quad \|S\|<32,\quad \|K\|<2^{30},\quad
 \|A-G_*\|<2^{34}R,\quad \|A\|<2,\quad\|A^{-1}\|<8 .
\]
These bounds also hold after substituting $(k,s)=(\eps^2 b,b/32)$. The real metrics in these neighborhoods are positive definite. The transported columns have norms below $16$ and change by less than $2^{20}R$. Their central Gram matrix is the restriction of $C_*$ to the source plane. Its determinant is at least one and each entry changes by at most $d=2^{45}R$, so the determinant has modulus at least $1-24d-2d^2>1/2$.

For clarity the standard Koszul formula suffices to estimate the complex numerator. Along either first flow, the other flow slot gives $|E_i A_{jk}|\le2/R$ by Cauchy's estimate. The brackets have at most one nonzero component of modulus two. Koszul's three derivative terms and three bracket terms, followed by raising an index, give $|\Gamma_{ij}^k|<2^{10}/R$. Cauchy's estimate in the first slot now gives $|E_l\Gamma_{ij}^k|<2^{10}/R^2$. The two derivative terms, two six-term products and bracket term of the curvature tensor bound each raised entry by $2^{25}/R^2$. Lower an index, sum the $6^4$ terms against the four transported columns and divide by the Gram determinant to obtain $|\Phi|<2^{70}/R^2<2^{400}$. In at most eighteen outer variables the coordinate Cauchy inequalities on the half polydisk give operator-norm bounds $2^{400}j!(10/R)^j<M$ for $0\le j\le3$, including for $f$.

\paragraph{Minimizing on normal disks.}
The background wedge estimates $\sec_G\ge\tau^2/72$ and $d(\cdot,\mathcal Z)\le40\tau$ for $\tau\le10^{-3}$ give normal Hessian $H\ge m I$, $m=2^{-16}$, by twice differentiating along unit normal geodesics at the zero set $\mathcal Z$. The lower bound on the Hessian follows since $2/(72\cdot40^2)>m$. At a zero flag put $\ell=\Phi_{ya}$ in normal coordinates. Completing the square and using the flat drift identity gives the normalized leading coefficient
\[
 J_\eps=\tfrac12\Phi_{aa}+\Phi_k-\tfrac12\ell^TH^{-1}\ell+
                   \frac{W^2\sigma_\eta}{16D},
\]
with derivatives evaluated at zero sources. Since $|W^2\sigma_\eta|\le4$, $D\ge5$ and $|D'|\le12$, the last term costs less than one upon $\eps$-differentiation. The formula for the derivative of an inverse and the uniform third derivative estimate yield
\[
 |J'_\eps|\le2M+M^2/m+M^3/(2m^2)+1<2^{3110}.
\]
Thus the isotropic bound $J_0>1/200$ gives $J_\eps>1/400$ for $0\le\eps\le2^{-3200}$.

Take $0<\eps\le2^{-3200}$ and $0<|t|\le2^{-2200}\eps$. Set $r=2^{-1200}$, $B=4M/m$. On the normal disk $|y|\le r$ the Hessian of $f$ in $y$ exceeds $m I/2$, since $M(r+|a|+b)<m/2$. Its gradient at zero has norm at most $2M|a|<mr/2$, hence its minimum is interior and attained at $|y_*|\le B|a|$. Retain $bf_b$ and the quadratic Taylor polynomial in $(y,a)$ at zero. The background value and its flag differential vanish, as does $\Phi_a$; the minimum of the retained polynomial is $a^2 J_\eps$ since $\eps^2 b=a^2$. At $y_*$ the discarded terms divided by $a^2$ have absolute value at most
\[
 M\left((B+1)\frac b{|a|}+\frac12\frac{b^2}{a^2}
                   +\frac{(B+2)^3}{6}|a|\right)<2^{-100},
\]
by $b/|a|\le2^{-2200}$, $|a|\le2^{-8600}$ and $B=2^{1042}$. This gives $f\ge a^2/800$ on every disk. Every flag within distance $r$ of $\mathcal Z$ belongs to such a disk by the first variation of distance. On the complement the background bound is at least $\min(10^{-6},r^2/1600)/72>2^{-2417}$. Its change is at most $2M|a|$, so the same sectional lower bound holds there. This completes the quantitative assertion of Theorem~\ref{thm:circle}.

\section{An explicit range for the two-sided deformation}\label{app:range}
For completeness we give conservative parameter values for Theorem~\ref{thm:main}. In this appendix $0<\eps\le 2^{-20000}$ and $0<|t|\le 2^{-18000}\eps$. The separation theorem uses its own small neighborhoods.

\paragraph{Background estimates.}
For $|\eps|\le1/100$ the squared horizontal area of a round orthonormal source pair is at most $36$ since $I\le C_\eps<6I$. The group sectional curvatures exceed $4/5$. Indeed for principal metric entries $I_i$ in $[a,b]=[100/101,100/99]$ the sectional curvature in the $ij$ plane has numerator $(I_i-I_j)^2+2I_k(I_i+I_j)-3I_k^2$ and denominator $I_i I_j I_k$. The curvature operator is diagonal in principal bivectors by the principal-axis half-turns. Its least eigenvalue is at least $(4a^2-3b^2)/b^3>4/5$. The squared area in a group factor is at least $(.99)^2$ times the squared norm of the corresponding moment wedge. If $\tau$ is the Euclidean norm of the four wedges in Section~\ref{short:geom}, the submersion formula gives $\Sec_{G_\eps}(C_\eps P)\ge\tau^2/72$.

The four unweighted wedges on a source flag are the same as in
Section~\ref{short:geom}. Hence for $\tau\le10^{-3}$ the distance in the
product Hopf trivialization to the common zero set $\mathcal Z$ is at
most $40\tau$ by \eqref{short:distance}. Along a normal geodesic
starting at $\mathcal Z$, its initial length equals the distance to
$\mathcal Z$. Twice differentiating the resulting quadratic lower
bound gives a normal Hessian at least $1/57600>m=2^{-16}$.
Outside the $r$-tube the sectional curvature is at least
$\min(10^{-6},r^2/1600)/72$.

\paragraph{Uniform derivatives.}
Write $g^{\rm aff}=G_\eps+\alpha h_\eps+\beta k_\eps-\gamma\Theta_\eps$. Take complex coordinate radii $R=2^{-100}$ for the fourteen product exponential flag coordinates, $\eps-\eps_c$ with $|\eps_c|\le1/100$, and $\alpha,\beta,\gamma$. The base exponential is quaternion multiplication by $\exp X$; the Grassmannian exponential rotates an orthonormal pair by the exponential of the skew block matrix with lower block $Y:P\to P^\perp$ and upper block $-Y^T$. Permit two additional complex group-flow coordinates for ordered Hopf derivatives of metric components. Conjugation of quaternions here is complex linear. The elementary matrix exponential estimate $\|\exp B-I\|\le \exp(\|B\|)-1$ bounds each change of a base quaternion or an initial plane vector by $\delta=2^{10}R$; the generator norms before the two flows are at most $\sqrt{42}R$ and $\sqrt{28}R$, respectively. These bounds also hold in orthonormal subspaces of flag coordinates.

Expanding $p u\bar p$ about its real center and using $|ab|\le2|a||b|$ gives $\|\Delta V_-\|<24\delta$. Thus $\|\Delta C\|<2^{20}R$, $\|G\|<2$, and $\|\Delta G\|<2^{21}R$ by inversion at the real center. The relative quaternion changes by at most $6\delta$, so $|w|<1.01$. The recurrence for both Chebyshev families then gives $|T_j|,|U_j|\le(5/2)^j$. The sum of absolute coefficients of each polynomial is $<8$, and $8(5/2)^8<2^{14}$. The bounds $|u|,|v_p|,|v_q|,|v|<2$ give norms $<16,8,16$ for $B_s,B_d,B_e$ (use $|u\times v|\le 2|u||v|$). Therefore $\|h_\eps\|<2^{12}$, $\|k_\eps\|<2^{22}$ and $\|\Theta_\eps\|<2^6$; here $\|T_{\rm sep}\|<16$, $\|T_*\|<8$. It follows that $\|g^{\rm aff}-G_{\eps_c}\|<2^{24}R$, $\|g^{\rm aff}\|<4$ and $\|(g^{\rm aff})^{-1}\|<16$.

The actual plane vectors $C_\eps U,C_\eps V$ have norms $<16$ and change by $<2^{22}R$. Each Gram entry changes by $<d=2^{31}R$, so the determinant changes by at most $24d+2d^2<1/2$ from its real value $\ge1$. Cauchy's estimate in the two separate flow variables bounds first and ordered second spatial metric derivatives by $2^{102}$ and $2^{202}$. In the Hopf Koszul formula these give bounds $2^{104}$ and $2^{204}$ for each lowered connection entry and its derivative. Raising an index and differentiating the inverse metric give bounds $2^{112}$ and $2^{224}$ for the raised connection vector and its derivative. The curvature formula with brackets $0,\pm2$ then gives bounds $2^{232}$ per raised component, $2^{237}$ per lowered component and $2^{243}$ for the full Euclidean tensor norm. Contracting with the plane vectors and dividing by the Gram determinant bounds the sectional function by $2^{260}<2^{512}$. Thus on the half-radius charts all joint derivative norms through order eight are bounded by $M=2^{4096}$, since $2^{512}j!(40/R)^j<M$ for $j\le8$. This also holds with the affine coefficients specialized to $(a,\eps^2 b,b/32)$ for independent $|a|,|b|\le R$.

\paragraph{The constants in the Taylor estimate.}
Differentiating $A_\eps+L_\eps k_\eps-\ell_\eps^TH_\eps^{-1}\ell_\eps/2$ in $\eps$ costs at most $2M+M^2/m+M^3/(2m^2)$. The additional derivative of $F_\eps/32$ is bounded by $2^{10}$, since the label numerator is independent of $\eps$ with $|U_\eta^2\sigma_\eta|\le6$, while $D_\eps>4$ and $|D'_\eps|\le13$. Thus the total derivative is $<2^{12400}$. The limiting bound $1/60$ implies a uniform bound $1/160$ throughout our interval.

Put $a=\eps t,\ b=t^2,\ r=2^{-5000}$. On a complete product-normal disk of radius $r$ the Hessian is at least $mI/2$, since $M(r+2|a|)<m/2$. The gradient at the center is at most $2M|a|<mr/2$. The minimum is interior and satisfies $|y_*|\le B|a|$ with $B=4M/m$. Expand the specialized affine sectional function in $(y,a,b)$ to second order, retaining its linear $b$ term, quadratic terms in $(y,a)$, and the zero constant and first-order terms in $(y,a)$. This is precisely the polynomial $P_\eps(y,t)$ in Section~\ref{sec:positivity}. The omitted terms at $y_*$ have size at most
\[
 M\bigl[(B+1)|a|b+b^2/2+(B+2)^3|a|^3/6\bigr]
 <2^{17000}\eps |t|^3 .
\]
Its ratio to $\eps^2t^2$ is at most $2^{-1000}$. Every flag within product distance $r$ of $\mathcal Z$ lies on one such disk by first variation at a closest point. At distance at least $r$ the wedge estimate gives background curvature at least $\min(10^{-6},r^2/1600)/72>2^{-10020}$. The change in curvature there is at most $2M|\eps t|<2^{-10021}$. Combining the two regions gives the stated lower bound. Positive definiteness on this interval follows also from $G_\eps>I/6$ and $2^{12}|t|+2^{23}t^2<1/12$.

\section{The sectional curvature numerator in the fixed frame}\label{sec:frame-formula}
We use two formulas for the same curvature numerator. The first, recalled here from \cite{Deng}, differentiates the metric in the six global Hopf fields. The coordinate formula in Section~\ref{sec:short-algebra} provides a separate calculation. Write $h$ for the round product metric and $\mathsf A$ for the metric endomorphism, so $g(X,Y)=h(\mathsf A X,Y)$. Extend the two vectors at the point of evaluation with constant Hopf components. Such extensions are Killing for $h$. Put
\[
 \mathcal D_X\mathsf A=\mathcal L_X\mathsf A,\qquad a_{XY}=h(\mathsf A X,Y),\qquad
 \beta_X=(\mathcal D_X\mathsf A)X-\tfrac12\nabla^h a_{XX},
\]
and $\chi_{XY}=(\mathcal D_X\mathsf A)Y+(\mathcal D_Y\mathsf A)X-\nabla^h a_{XY}$.
If $J_X$ has columns $[X,E_j]$ in this frame, then
$\mathcal D_X\mathsf A=X(\mathsf A)+[J_X,\mathsf A]$.
With $B=[X,Y]$ and all inner products computed in the round frame, the numerator for the sectional curvature convention giving the unit sphere curvature $+1$ is
\begin{align}
 {\cal R}(X,Y)
 ={}&\tfrac32\langle({\cal D}_Y\mathsf A)X-({\cal D}_X\mathsf A)Y,B\rangle
 +\tfrac12\langle({\cal D}_X{\cal D}_Y+{\cal D}_Y{\cal D}_X)\mathsf A\,X,Y\rangle
 \notag\\
 &-\tfrac12\langle{\cal D}_X^2\mathsf A\,Y,Y\rangle
  -\tfrac12\langle{\cal D}_Y^2\mathsf A\,X,X\rangle
  -\tfrac12\langle[X,B],\mathsf A Y\rangle
  +\tfrac12\langle[Y,B],\mathsf A X\rangle \notag\\
 &-\tfrac34\langle\mathsf A B,B\rangle
  -\langle\mathsf A^{-1}\beta_Y,\beta_X\rangle
  +\tfrac14\langle\mathsf A^{-1}\chi_{XY},\chi_{XY}\rangle .
 \label{eq:fixed-frame-numerator}
\end{align}
The denominator is $a_{XX}a_{YY}-a_{XY}^2$. The right-invariant fields satisfy $[E_i,E_j]=2\sum_k\epsilon_{ijk}E_k$ in either sphere factor and commute across the factors. For a source pair $u,v$ the actual vectors to insert here are $X=Cu$ and $Y=Cv$. One freezes these coefficients for the spatial derivatives in \eqref{eq:fixed-frame-numerator}. In differentiating the resulting sectional function on the bundle of flags one also differentiates the columns $Cu,Cv$.

There is a direct polynomial test for the sign. For either cometric $C$ put $d=\det C$, $B_0=\operatorname{adj}(C)(C+H)\operatorname{adj}(C)$, where $H=\eps tT+t^2(\eps^2K-S/32)$. In the fixed frame $\mathsf A=B_0/d^2$. Substitution in \eqref{eq:fixed-frame-numerator} gives
\[
 \Sec_g(X\wedge Y)=
 \frac{N}{\det(B_0)\big[(X^TB_0X)(Y^TB_0Y)-(X^TB_0Y)^2\big]},
 \qquad N=d^4\det(B_0)\,{\cal R}(X,Y).
\]
Here $N$ is polynomial in the quaternion coordinates and the frozen vector components, with rational coefficients for rational parameters. Indeed the Hopf derivatives preserve polynomiality. First and second derivatives of $\mathsf A$ have denominators dividing $d^3$ and $d^4$, respectively, while $\mathsf A^{-1}=d^2\operatorname{adj}(B_0)/\det(B_0)$. The displayed denominator is positive for independent real vectors whenever the metric is positive definite.

\section{Quaternionic labels, the diagonal action and a polynomial metric}
\label{app:realizations}

\paragraph{The first-family coefficient in moment coordinates.}
For the prescribed seed $a=e_1,b=e_2$, the two contractions in
\eqref{eq:var-residual} satisfy the identities
\begin{equation}\label{eq:labels-DE}
 D=\tfrac12(n_1m_2+n_2m_1),\qquad E=\tfrac12(n_3-m_3).
\end{equation}
Indeed, for imaginary $h$ the squared norm of its projection to
$L^\perp$ is
$\big((1-n\cdot m)|h|^2+2(n\cdot h)(m\cdot h)\big)/2$,
by the projector $(I-L_nR_m)/2$. Polarizing the displayed norm at $e_1,e_2$ gives $D$, since the projection preserves the transverse inner product of the corresponding seed variations as in Section~\ref{sec:short-algebra}.
For $u=pe_1$ and $v=pe_2$ the quaternion convention gives
\[
  2\im(u)\times\im(v)=u\bar v-\bar v u=\ad_p e_3+e_3 .
\]
Taking the inner product with $n$ and using $m=-\ad_{p^{-1}}n$ proves
the identity for $E$. Thus only the two moments and the relative
circle angle enter the reduced coefficient on the first family.

\paragraph{A length test for the two-sided metric.}
Let $s=e_1$ and $\Phi_s(p,q)=(sp,sq)$. At $(1,1)$ take
$X=(n,n)$, $n=(e_1+e_3)/\sqrt2$. The Hopf components of
$Y=(\Phi_s)_*X$ at $(s,s)$ are $(n',n')$ with
$n'=(e_1-e_3)/\sqrt2$. Put $d=5+4\eps$ and $F=F_s(1)=74786/100000$.
For the complete two-sided metric \eqref{eq:ourmetric} one has
\begin{equation}\label{eq:finite-action-witness}
 g_{\eps,t}(Y,Y)-g_{\eps,t}(X,X)
  =\frac{8\eps}{5d}
    +t^2\left(\eps^2 F-\frac1{32}\right)
        \left(\frac1{50}-\frac3{2d^2}\right).
\end{equation}
To verify this, on the diagonal write $R=\ad_p$. The cometric on
vectors $(h,h)$ acts on each component by
$I+2P_\eps+2RP_\eps R^T$. At the identity this matrix takes $n$ to
$dn$. At $p=s$, conjugation takes $A$ to $-A$, so the matrix is $5I$.
The background squared lengths are therefore $2/d$ and $2/5$.
The relative imaginary part vanishes at both points, and the skew
mixed block contributes zero on diagonal vectors. The matrices $B_s$
at the two points are $\operatorname{diag}(1,1,2)$ and
$\operatorname{diag}(1,1,0)$, respectively. The $B_d$ term evaluates to
zero on the chosen vector at each point, and $B_e=0$. The two evaluations
of $\Theta_\eps$ are $3/(2d^2)$ and $1/50$, which proves
\eqref{eq:finite-action-witness}. For $0<\eps\le1/100$ the right hand
side is positive since $\eps^2F<1/32$ and $d^2<75$. In particular
the circle of simultaneous left multiplications generated by $e_1$
acts nonisometrically on the final positively curved metrics. The same
calculation applies to the backgrounds at $t=0$ for these values of $\eps$.

\paragraph{A positive metric polynomial in the fixed Hopf frame.}
We now construct a polynomial approximation to a member of the
two-sided family at a specified parameter pair. For either cometric $C$ write $H=\eps tT+t^2(\eps^2K-S/32)$
and let $E$ denote the row of round Hopf fields. From $g=G+GHG$,
the Gram matrix of $g$ in the global moving frame $EC$ is exactly $C+H$.
Here $C$ has spatial degree at most four, $w$ has degree two, and
$B_s,B_d,B_e$ have degrees at most two, two and four. Hence the Gram
matrix in this frame has degree at most twenty in the quaternion coordinates
and has rational coefficients for rational parameters. Even at the isotropic
background one can see the effect of the frame choice. Take $p=1$ and
$q=w+s e_2$, $w^2+s^2=1$. On the two axial components $C_0$ has
eigenvalues $1,5$. On the two perpendicular planes its diagonal blocks
are $3I$ and the lower off-diagonal block $I+\ad_q$ has both singular values
$2|w|$. Thus
\[
 \operatorname{tr}(G_0)=\frac65+\frac{12}{9-4w^2}.
\]
If the fixed-frame entries of $G_0$ were polynomial on the two
spheres, the trace restricted to this circle would be a polynomial
in $w,s$. Averaging over $s$ and $-s$ and substituting
$s^2=1-w^2$ would give a polynomial in $w$, contradicting the formula.

\begin{proposition}\label{prop:polynomial-metric}
There is a metric on $S^3\times S^3$ whose coefficients in the fixed
round Hopf frame are rational polynomials of total spatial degree at
most $768012$ and whose minimum sectional curvature is at least
$2^{-116000}/640$.
\end{proposition}
\begin{proof}
Take $\eps=2^{-20000}$ and $t=2^{-38000}$ in \eqref{eq:ourmetric}.
The curvature bound of Appendix~\ref{app:range} is $\min\Sec_g\ge2^{-116000}/320$.
Write $G=C^{-1}$, so that $g=G+GHG$. For the Chebyshev polynomial of
the first kind $T_8$ set
\[
 r(x)=\frac{T_8((3-x)/2)}{T_8(3/2)},\qquad
 P(x)=\frac{1-r(x)}{x}\sum_{j=0}^{11999}r(x)^j .
\]
The doubling identity gives $T_8(3/2)=2207/2$. Since $r(0)=1$,
$P\in\mathbb Q[x]$, $\deg P=95999$, and $xP(x)=1-r(x)^{12000}$.
Our fixed-frame matrix is
\[
   g_{\rm pol}=P(C)+P(C)H P(C).
\]

We bound its change in curvature uniformly over all real flags.
Allow the two ordered complex Hopf flow variables of
Appendix~\ref{app:range} to range over disks of radius $R_0=2^{-100}$.
At the real center let $C_0$ be the isotropic cometric. Its spectrum
is contained in $[1,5]$. The change of inertia contributes at most
$4\eps$ to $\|C-C_0\|$ at the real point, and the spatial displacement
adds at most $2^{20}R_0$. Put $Z=(3I-C)/2$, $Z_0=(3I-C_0)/2$.
Then $\|Z-Z_0\|<2^{-79}$. Since $\|T_j(Z_0)\|\le1$, the recurrence
$T_{2j}=2T_j^2-I$ gives
\[
 \|T_{2j}(Z)-T_{2j}(Z_0)\|\le6\|T_j(Z)-T_j(Z_0)\|
\]
whenever the last norm is at most one. After three doublings we obtain
$\|r(C)\|\le(1+216\cdot2^{-79})/(2207/2)<2^{-10}$ also at complex
points. Hence
\[
 \|P(C)-G\|=\|G r(C)^{12000}\|<2^{-119999}.
\]
Here $\|G\|<2$ and $\|G-C_0^{-1}\|<2^{-78}$ follow by inversion at
$C_0$. The source estimates in Appendix~\ref{app:range} give
$\|H\|<2^{-100}$ on these disks. Expanding the difference of the two
quadratic products gives $\|\Delta\|<2^{-119998}$ for
$\Delta=g_{\rm pol}-g$.

For a complex scalar $\zeta$ put $g_\zeta=g+\zeta\Delta$.
For $|\zeta|\le2^{118000}$ the estimates above give
$\|g_\zeta-C_0^{-1}\|<d_0=2^{-74}$ on both spatial flow disks.
Consequently $\|g_\zeta\|<2$ and $\|g_\zeta^{-1}\|<6$ there,
and $g_1$ is positive definite at every real point. Fix a real
round-orthonormal pair $U,V$ at that point. The central Gram determinant
under $C_0^{-1}$ is at least $1/25$ and its entries have absolute value
at most one. The modulus of the Gram determinant under $g_\zeta$ is
therefore at least $1/25-4d_0-2d_0^2>1/32$.
The ordered Hopf derivative estimates of Appendix~\ref{app:range}
apply to $g_\zeta$, since the two spatial disks have the same radii and
the bounds on the metric and its inverse are smaller. They give
$\|\operatorname{Rm}(g_\zeta)\|<2^{243}$ at the real center.
The continued sectional function $f(\zeta)$ for $U,V$ is holomorphic
and has modulus less than $2^{248}$. By the Cauchy coefficient estimate,
\[
 |f(1)-f(0)|\le\frac{2^{248}}{2^{118000}-1}
              <\frac{2^{-116000}}{640}.
\]
This proves the curvature assertion. Since the spatial degrees of $C,H$
are at most four and twenty, the degree of the displayed matrix is at
most $2\cdot4\cdot95999+20=768012$. Each dual Hopf form is the
restriction of an ambient form with linear integral coefficients.
Thus the tensor also admits an extension in ambient differentials
with rational polynomial coefficients of degree at most $768014$.
\end{proof}

\section{Other inertia matrices and scalar correctors}\label{app:variants}
We use the two-sided background of Theorem~\ref{thm:main}. For symmetric
matrices $A_+,A_-$ of operator norm at most one, put
\[
 P_\pm=I+\eps A_\pm,\qquad C=I+V_+P_+V_+^*+V_-P_-V_-^*,\qquad G=C^{-1}.
\]
Use this $G$ on both sides of each physical source matrix and write the
resulting metric as $G+\eps t h+t^2(\eps^2 k-\lambda\Theta)$.
The fixed-frame scalar weights of $K$ and the amplitude $\lambda$ are
specified below. We write $A_d(x,y,z)=(z,dy,x)$, so $A_0$ is the
matrix used in the two-sided construction.

\subsection{A family of independently varying inertia matrices}
Set $A_*=A_{3/4}$ and
$\delta=\max\{\|A_+-A_*\|,\|A_--A_*\|\}$. Take the thirteen
coefficients of \eqref{eq:ourmetric}, and set $a=1/20$ and
$\lambda=4a/5=1/25$. The isotropic coefficient
$B_0=Q_0(h)+L_0k$ satisfies $B_0\ge a\rho$ on type I by
\eqref{eq:type-I-seed-gap} and $B_0>12$ on type II.
Indeed $P_\pm=I$ at $\eps=0$. All spatial jets of the isotropic
background and its source tensors therefore agree with those used in
Section~\ref{sec:positivity}.

For a symmetric contraction $B$ put
$W_B(x)=(Bx)\times x$, $V_B=(dW_B)W_B$, and denote by
$U_\eta=W_{A_+,n}+\eta W_{A_-,m}$ the field on the oriented labels.
The two horizontal group geodesics have initial body velocities
$-P_+n,-P_-m$. Conservation of spatial momentum gives the moving
label equation with $U_\eta$ in \eqref{eq:var-drift}. In particular
the extra limiting term is $2\lambda U_\eta^2\sigma_\eta/D_0$,
where $(\sigma_+,D_0)=(\rho,5)$ on type I and
$(\sigma_-,D_0)=(1+n_1m_1-n_2m_2,9)$ on type II.

First take $A_+=A_-=A_*$. Write $z_e$ for the column consisting of
$1$ and the 21 quadratic monomials in the six entries of $(n,m)$,
and $z_o$ for the six linear monomials. With the monomial ordering
recorded in \nolinkurl{shape_sos_certificate.json}, the following
identity holds over $\mathbb Q$:
\[
 \rho+\frac8{25}U_+^2\rho-\frac38
 =z_e^TG_ez_e+z_o^TG_oz_o+q_n(|n|^2-1)+q_m(|m|^2-1).
\]
The file gives both symmetric rational matrices and both quadratic
multipliers. The left side can be reconstructed directly from
$W_{A_d}(x,y,z)=(y(dz-x),x^2-z^2,y(z-dx))$. More generally, for
$\sigma=1+n^TJm$ one obtains
\begin{equation}\label{eq:variant-product}
 U_\eta^2\sigma=V_{A_+}(n)^TJm+
 2\eta W_{A_+}(n)^TJW_{A_-}(m)+n^TJV_{A_-}(m).
\end{equation}
The coefficient comparisons and the $22+6$ positive diagonal
pivots in the exact $LDL^T$ factorizations are checked by \nolinkurl{verify_shape_sos_pure.py}
over the rationals. Since both sphere constraints vanish, the type-I
coefficient is at least $3a/8=3/160$.

For independent matrices, $\|W_B\|\le1$, $\|dW_B\|\le2$ on $S^2$.
Indeed $dW_B(x)h=(Bh)\times x+(Bx)\times h$. Thus changing $B$ by
at most $\delta$ changes $W_B,dW_B,V_B$ by at most
$\delta,2\delta,4\delta$, respectively. For either label function
$\|J\|\le1$, so \eqref{eq:variant-product} changes by at most
$12\delta$. On type I the complete leading coefficient is at least
\[
 a\left(\frac38-\frac{96}{25}\delta\right)
 \ \ge\ \frac{9a}{25}=\frac9{500}\qquad(\delta\le1/256).
\]
On type II, \eqref{eq:variant-product} has absolute value at most
six and hence the loss is at most $4\lambda/3$.

The estimates of Appendix~\ref{app:range} apply to these pairs.
In fact each $P_\pm$ has eigenvalues in $[.99,1.01]$ for
$|\eps|\le.01$. This is the interval used in the factor-curvature
and area estimates. The four source wedge maps do not involve
$A_\pm$, and conserved spatial momenta give the horizontal flats
for each choice of $P_\pm$. Thus the source zero set, the normal
Hessian estimate and the distance bound apply to both factors
independently. First variation on a flat uses the same restrictions
of the physical source matrices. The complex chart estimates use
$\|A_\pm\|\le1$ and $\|\partial_\eps P_\pm\|\le1$. The limiting
gap exceeds $1/80$, which suffices for the bound $1/160$ after the
$\eps$ variation in Appendix~\ref{app:range}. We obtain
\[
 0<\eps\le2^{-20000},\qquad 0<|t|\le2^{-18000}\eps
 \quad\Longrightarrow\quad \min\sec\ge\eps^2t^2/320 .
\]
There is an open set of such pairs in the twelve real matrix
parameters. Indeed the balls of radius $1/2048$ about
$(1-1/1024)A_*$ consist of strict contractions at distance less
than $3/2048$ from $A_*$. The dimension here refers to the inertia
parameters. The isometry classification of this family is open.

\subsection{An exact analytic corrector and a degree-thirty alternative}
Put $\mu=(3\sqrt2-1)/40$ and $\ell=3-2\sqrt2$. In the same source
matrix $K$, an alternative choice of the three scalar functions is
\begin{align*}
 F_s(w)&=\frac{15}{9-4w^2}-\sqrt5
    -\frac{3}{4\sqrt2}\sum_{j\ge1}\frac{\ell^{2j}T_{2j}(w)}{j^2},\\
 F_d(w)&=\frac{30w}{9-4w^2}-10w
    -3\sqrt2\sum_{\substack{j\ge1\\j\ {\rm odd}}}
      \frac{\ell^jT_j(w)}{j^2},&
 F_e(w)&=-10+\frac{30}{9-4w^2}.
\end{align*}
These are the sums of the infinite Chebyshev series computed in
Section~\ref{sec:short-algebra}. They are holomorphic on a neighborhood
of the filled Bernstein ellipse $E_2$. The three exact scalar residuals
in that computation are $(\mu,0,0)$, giving $B_0=\mu\rho$.
On type II, $F_d(0)=0$ and $F_e(0)=-20/3$. The pure seed and mixed
bounds of Section~\ref{sec:short-algebra} therefore give
$B_0\ge48-24-15/2-10/3>25/2$.

With $A_+=A_-=A_0$ and $\lambda=5\mu/8$, the normalized limiting
coefficient on type I is $\rho+U_+^2\rho/4$. For $c=n_3m_3\ge0$
the inequalities in Section~\ref{sec:positivity} bound this below
by $1-c+c(3c-2)/2=1/3+3(c-2/3)^2/2$.
For $c\le0$ the bound is $1-c+c/2\ge1$. On type II the loss is
at most $4\lambda/3$. Thus the entire zero set has gap at least
$\mu/3$. For the pair $(A_*,A_*)$ and for the independent pairs
above, take $\lambda=4\mu/5$. The Gram identity and its perturbation
bound give the respective gaps $3\mu/8$ and $9\mu/25$.

A finite alternative uses the coefficients of
\nolinkurl{prior_core/common_corrector.json} in the series
$\sum_{j=0}^{30}s_jT_j,\sum_{j=0}^{30}d_jT_j,\sum_{j=0}^{30}e_jU_j$.
The rational Bernstein certificate gives $A_1\ge2/25$ and
$|B_1|,|C_1|\le10^{-5}$ in \eqref{eq:var-residual}. Since
$|D|,|E|\le\rho/2$, it gives $B_0\ge a_{30}\rho$ with
$a_{30}=7999/100000$. At zero the three scalar weights have
$|F_s(0)|<1$, $F_d(0)=0$, $|F_e(0)|<7$, giving $B_0\ge12$ on
type II. Replace $\mu$ by $a_{30}$ in the amplitudes and lower
bounds of the preceding paragraph. Each coefficient list has
absolute sum less than eight, so the three functions are bounded by
$8\cdot31(11/10)^{30}<2^{14}$ on $E_{11/10}$.
The analytic weights above have modulus less than $32$ on $E_2$
by direct summation. Both alternatives therefore satisfy the
holomorphic and leading-gap hypotheses just used. The corresponding
bounds on $\eps,t$ and sectional curvature are the same. Detailed
coefficient derivations are given in the archived
\nolinkurl{main_potential.tex} and \nolinkurl{rational_alternative.tex}.

\subsection{A two-flag upper bound for quadratic potentials}
Fix $A_0$ in both factors and the exact analytic corrector, so
$B_0=\mu\rho$. Suppose that the three tangential entries of an
additional tensor $S_\eps$ on every type-I flat are fixed even
quadratic functions of its oriented labels for every small $\eps$.
Here even means invariant under $(n,m)\mapsto(-n,-m)$, and constants
are allowed. In the two flat coordinates $\alpha,\beta$ put
\[
 f=S_{\alpha\alpha}+S_{\beta\beta}-2S_{\alpha\beta}
    =c+n^TBn+m^TCm+n^TJm.
\]
Both coordinate derivatives on labels equal $-2\eps U_+$. The
linearized Gauss equation gives
$L_\eps(-S_\eps)=2\eps^2 U_+^2f/D_\eps$.
Use the two pairs $n=m=v_\pm=(0,\pm1/\sqrt3,\sqrt{2/3})$.
Each is realized at $p=e_1$, $r=np$, $q=(3p+4r)/5$.
Indeed $p$ anticommutes with $n$, so the right label is
$-p^{-1}r=n$. At these flags the matrices
$U_+^2(nn^T),U_+^2(mm^T),U_+^2(nm^T)$ all equal
\[
 \begin{pmatrix}0&0&0\\0&0&\mp\sqrt2\\0&\mp\sqrt2&0\end{pmatrix},
\]
as follows from \eqref{eq:variant-product}. They average to zero.
Since $\rho=1/3$ at both flags, the average of the two limiting
coefficients is $\mu/3$ for every allowed $f$. The preceding
construction attains this upper bound on the minimum. The
conclusion concerns this fixed background, analytic corrector and
specified class of flat restrictions.

\subsection{Explicit failures at a larger parameter}
At $\eps=1/40$ the analytic corrector with the original inertia
matrices has two rational flags at which the complete leading
coefficient $q+\lambda F_\eps$ satisfies, respectively,
\[
  q<-1/100,\quad 0<F_\eps<1/100,\qquad
  q<1/2,\quad F_\eps<-4/5 .
\]
The first excludes $\lambda\le1$, and the second excludes
$\lambda\ge1$, for strict leading positivity on the entire zero set
at this fixed $\eps$. Coordinates and certified enclosures are in
\nolinkurl{potential_fixed_epsilon_obstruction.json}.
Actual sectional curvatures were also enclosed on specific shifted
planes for $\eps=1/40$ and $t=10^{-8}$. With the analytic corrector,
the original pair and $\lambda=5\mu/8$ give
$-1.22\cdot10^{-21}<\sec<-1.21\cdot10^{-21}$. The pair
$(A_*,A_*)$ and $\lambda=4\mu/5$ give
$-1.73\cdot10^{-21}<\sec<-1.72\cdot10^{-21}$. The two interval
calculations include the analytic tails and check positive
definiteness of the metric at the evaluated point. See
\nolinkurl{potential_actual_negative_member.json} and
\nolinkurl{changed_shape_strict_failure.json}.
Finally a different profile fitted to 2,715 flags at $\eps=1/40$
has a complete leading coefficient in $(-1/100,-9/1000)$ at the
rational flag in \nolinkurl{adaptive_profile_strict_failure.json}.
This last interval refers to a coefficient in the expansion in $t$.
The two negative curvature intervals concern specified members at
finite $t$. All three computations are outside the parameter
interval of Appendix~\ref{app:range}.

\section{Verification of the curvature computations}\label{app:code}
The supplementary archive contains the symbolic inputs and outputs, code for reproducing them, and the fixed-frame identity used in Appendix~\ref{sec:frame-formula}. The following computations enter the argument at different points.

\paragraph{The two normal forms.}
The coordinate calculation starts from the perturbed metric in Section~\ref{sec:short-metric}. The second calculation replaces its Christoffel curvature evaluator with \eqref{eq:fixed-frame-numerator}. They share the coordinate charts, parameter field and definition of the minimized coefficient. Both compute every polarized entry, 36 entries on the first family and 45 on the second. The programs also compare the Hessian, mixed derivatives and affine quadratic coefficients before minimization. Appendix~\ref{sec:two} gives the two real matrices for the first family. For the second, the solution vector in Section~\ref{sec:short-algebra} can be multiplied directly by the recorded rational Hessian to recover the full slope.

\paragraph{The scalar and remainder estimates.}
The programs \nolinkurl{fourier_bounds.py} and \nolinkurl{normal_constants.py} check the three Fourier error bounds and the scalar inequalities for the expanded parameter range of Theorem~\ref{thm:circle}. For Theorem~\ref{thm:main}, \nolinkurl{spectral_gap.py} checks the Bernstein coefficient inequality and \nolinkurl{check_scales.py} checks the scales in Appendix~\ref{app:range}. The estimates cover the entire flag bundle through the geometric distance bound and uniform Taylor inequalities in the text.

\paragraph{Specified flags at finite parameters.}
For $\eps=2^{-13000}$ and $t=\pm2^{-21400}$, let $P_{\mathrm I},P_{\mathrm{II}}$ denote the transported planes with source data $p=q=e_1$, $n=e_3$, and $p=1$, $q=-e_3$, $n=e_2$, respectively. Independent frame and coordinate evaluations give identical rational numbers for each sign, with
\[
\begin{aligned}
1249999&\le10^8\Sec_{\widehat g}(P_{\mathrm I})/(\eps t)^2<1250000,\\
6038877555&\le10^8\Sec_{\widehat g}(P_{\mathrm{II}})/(\eps t)^2<6038877556 .
\end{aligned}
\]
These evaluations check the implementation on the specified members. The archive also contains the exceptional-phase calculations, the diagonal Ricci calculation of Proposition~\ref{prop:nonround}, and the polynomial-metric checks of Appendix~\ref{app:realizations}. The archive's top-level \nolinkurl{reproduce.py} runs the quick checks. The option \texttt{--full} rebuilds the curvature tensors and \texttt{--variants} replays the additional inertia and corrector checks.

\section*{AI USE DECLARATION}
OpenAI's ChatGPT and Codex were used in developing the one-circle and two-sided perturbations (Sections~\ref{sec:short-metric} and~\ref{sec:two-sided}), deriving the normal curvature coefficients and their reduction (Section~\ref{sec:short-algebra} and Appendix~\ref{sec:two}), and finding the uniform remainder estimates (Section~\ref{sec:short-closure} and Appendices~\ref{sec:short-remainder} and~\ref{app:range}). They also contributed to the intrinsic comparison in Section~\ref{sec:comparison-gfl}, the polynomial constructions, and the design, implementation and execution of the accompanying symbolic calculations. These tools assisted with drafting and revising the text. The authors take full human responsibility for the content of the paper.

\begin{flushleft}\footnotesize
$^1$School of Mathematical Sciences and LPMC, Nankai University, Tianjin 300071, P.R. China\\
$^2$College of Mathematics, Tianjin Normal University, Tianjin 300387, P.R. China\\
$^3$School of Mathematical Sciences, Tianjin University of Technology, Tianjin 300384, China
\end{flushleft}
\end{document}

\maketitle
\begin{abstract}
We vary the symmetric actor matrix while keeping the isotropic
background, quaternionic source tensors and common analytic corrector
fixed. For one rational shape and amplitude ratio, an independently
verified rational Gram certificate gives a limiting type-I budget
at least $3\mu/8$. We state explicitly why the background, full-normal
and quantitative arguments extend. This is an internal research
supplement, conditional on the companion construction's stated
geometric and exact-curvature inputs; it is not an externally reviewed
new existence theorem or a claim about distinct isometry classes.
\end{abstract}

\section{The changed background}
For $|d|\le1$, set
\[
 A_d=\begin{pmatrix}0&0&1\\0&d&0\\1&0&0\end{pmatrix},
 \qquad P_{\eps,d}=I+\eps A_d.
\]
Its eigenvalues are $-1,d,1$, so $\|A_d\|=1$. Replace $P_\eps$ by
$P_{\eps,d}$ in both acting $SU(2)$ factors and in
\[
 C_{\eps,d}=I+V_+P_{\eps,d}V_+^*+V_-P_{\eps,d}V_-^*,
 \qquad G_{\eps,d}=C_{\eps,d}^{-1}.
\]
Define $h_{\eps,d},k_{\eps,d},\Theta_{\eps,d}$ by exactly the same
source matrices $T_*+32T_{\rm sep}$, $K$, and
$\operatorname{diag}(B_s,0)$ as before, with $G_{\eps,d}$ on both sides.
All are single global real-analytic tensors. No flagwise choice or
isometric-action assumption is added to the source corrections.

\begin{proposition}[Geometric inputs retained]
For each fixed $|d|\le1$ and $|\eps|\le1/100$, the complete source
zero set, its two compact clean six-dimensional branches, the source
normal Hessian bound $1/108$, and the wedge-distance bound with
constant $22$ are the same as in the companion construction.
The first-null property and the isotropic effective curvature
identities are unchanged.
\end{proposition}
\begin{proof}
The eigenvalues of $P_{\eps,d}$ lie in $[.99,1.01]$.
The factor curvature proof uses only this interval: the acting
$SU(2)$ metric eigenvalues lie in $[100/101,100/99]$, giving the same
positive sectional lower bound $851499/1020100$.
The quotient action is still free and isometric on the product, so
the same ambient curvature squares give the same necessary zero
conditions. Conserved spatial momenta give the same horizontal
product-geodesic surfaces, now with body velocities $-P_{\eps,d}n$
and $-P_{\eps,d}m$. These prove sufficiency and total geodesy.

The source wedge residuals and their derivative do not involve $P$.
Their normal block estimate, the group metric area weights, and
$I\le C_{\eps,d}<6I$ consequently give exactly the preceding
$1/108$ bound. The proof of distance $\le22$ times the wedge norm
depends only on the source incidence geometry and round moment maps,
so it is unchanged. This is not an extrapolation of a fixed-base
matrix to exceptional strata.

The source restrictions giving first-nullness and the type-I
separator annihilator do not involve $A$. At $\eps=0$,
$P_{0,d}=I$ for every $d$, and all spatial jets of the background and
source tensors agree with those of the original isotropic metric.
Thus the already certified full normal identities
$\mathcal B_0=\mu\rho$ on type I and $\mathcal B_0\ge25/2$ on
type II are unchanged.
\end{proof}

\section{Drift and the rational certificate}
For $n=(x,y,z)$,
\[
 W_d(n)=(A_dn)\times n
       =\big(y(dz-x),\ x^2-z^2,\ y(z-dx)\big).
\]
Write $U_{+,d}=W_{d,n}+W_{d,m}$ and
$U_{-,d}=W_{d,n}-W_{d,m}$. The moving-flat and single-potential
calculation gives
\[
 L[-\Theta_{\eps,d}]=\eps^2 F_{\eps,d},\qquad
 F_{\eps,d}=
 \begin{cases}
 2U_{+,d}^2\rho/D_\eps,&\mathrm I,\\
 2U_{-,d}^2\sigma/D_\eps,&\mathrm {II}.
 \end{cases}
\]
Here $\rho=1-n_3m_3$ and $\sigma=1+n_1m_1-n_2m_2$.
Independent exact ambient curvature calculations on both branches,
including $\eps=\pm1/40$ and $0$, agree with this formula for
$d=3/4$; these finite checks calibrate the formula, not its globality.

Now fix
\[
 d=3/4,\qquad\lambda=\frac45\mu,
 \qquad\mu=\frac{3\sqrt2-1}{40}.
\]
On type I the limiting coefficient is
\begin{equation}\label{eq:poly}
 \mu\left(\rho+\frac8{25}U_{+,3/4}^2\rho\right).
\end{equation}
The certificate file \path{shape_sos_certificate.json} supplies
two rational positive definite Gram matrices $G_e$ of size $22$ and
$G_o$ of size $6$, and two rational quadratic polynomials $q_n,q_m$.
Let $z_e$ contain $1$ and all $21$ degree-two monomials in the six
coordinates of $(n,m)$; let $z_o$ be those six coordinates.
The exact polynomial identity is
\begin{align*}
 \rho+\frac8{25}U_{+,3/4}^2\rho-\frac38
 ={}&z_e^TG_ez_e+z_o^TG_oz_o\\
 &+q_n(|n|^2-1)+q_m(|m|^2-1).
\end{align*}
The independent verifier reconstructs the left side using
\[
 U_+^2\rho=-((\mathrm dW)_nW(n))_3m_3
      -2W(n)_3W(m)_3-n_3((\mathrm dW)_mW(m))_3,
\]
checks every coefficient over $\mathbb Q$, and checks all $22+6$
leading principal minors of the Gram matrices over $\mathbb Q$.
Thus \eqref{eq:poly} is at least $3\mu/8$ on the entire
$S^2\times S^2$, including all sign and endpoint regions.
No numerical solver status or sampled minimum enters this inequality.

On type II, $\|A_d\|\le1$ gives
$\|W_d\|\le1$, $\|\mathrm dW_d\|\le2$ and
$|U_{-,d}^2\sigma|\le6$. Thus $F_{0,d}\ge-4/3$.
Since $0<\lambda<2/25$, its whole-branch budget is at least
$25/2-8/75$, which is much larger than $3\mu/8$.
The complete zero set therefore has the certified limiting gap
$3\mu/8$. This is a lower bound, not a claim of an optimal shape or
optimal amplitude in this larger family.

\section{Quantitative transfer and scope}
Every complex chart estimate in the quantitative appendix uses only
$\|A\|\le1$, not the individual entries of the original matrix.
In particular $\|\Delta P\|\le|\Delta\eps|$, all Neumann bounds
remain valid, and the source matrices defining $h,k,\Theta$ are
unchanged. The bound $\|\Theta\|<2^6$ holds on the same polydisks.
For fixed source labels the numerator $U_{\eta,d}^2\sigma_\eta$ is
independent of $\eps$ and has absolute value at most $6$.
The flat Gram determinant is $>4$ and its $\eps$ derivative is $<13$,
so $|\partial_\eps F_{\eps,d}|<2^{10}$.
The preceding proposition also supplies the changed background
hypotheses. Thus the entire quantitative proof, including its
complete-normal and complement arguments, repeats with unchanged
constants; this is more than a substitution of the drift tensor alone.

Consequently its proposed explicit intervals and curvature bound
apply to
\[
 g_{\eps,d}+\eps t h_{\eps,d}
       +t^2(\eps^2k_{\eps,d}-\lambda\Theta_{\eps,d})
\]
with the displayed $d$ and $\lambda$, conditional on the full set of
companion inputs and the written quantitative proof.
This is an additional route from the same isotropic parent; no
comparison of final isometry classes is asserted.

\paragraph{Reproduction.}
Run \path{verify_shape_sos.py} with SymPy and python-flint. It does
not need CVXPY or a numerical semidefinite solver. The solver used to
propose the certificate reported an inexact numerical status; the
retained certificate was rounded, repaired coefficientwise over
$\mathbb Q$, and then independently verified exactly. A different
solver output or a successful float status would not have sufficed.
External mathematical review of the full construction remains pending.

\maketitle
\section{Thirteen rational coefficients}
The finite alternative can be reduced further. In the same global
source formula for $K$, use the following three polynomials:
\begin{align*}
 F_s^{[8]}&=\frac{63686T_2+9508T_4+1389T_6+203T_8}{100000},\\
 F_d^{[8]}&=\frac{-560331T_1+74529T_3+10906T_5+1591T_7}{100000},\\
 F_e^{[8]}&=\frac{-618034U_0+55728U_2+8131U_4+1186U_6+173U_8}{100000}.
\end{align*}
All polynomials are evaluated at $w$. These are thirteen explicit
rational coefficients. The $T_j,U_j$ conventions are those of the
preceding supplement. Write $k_\eps^{[8]}=G_\eps K^{[8]}G_\eps$.
This is again a single global analytic tensor, including the diagonal
and antidiagonal. The coefficient choice was suggested by the earlier
rational table, but its error and positivity are verified anew below.

Use the original actor $A_0$ and the rational amplitude $1/32$:
\begin{equation}\label{eq:degree8metric}
 g_{\eps,t}^{[8]}=g_\eps+\eps t h_\eps+
      t^2\left(\eps^2 k_\eps^{[8]}-\frac1{32}\Theta_\eps\right).
\end{equation}
The full metric is a rational function of quaternionic coordinates
when $\eps,t$ are rational. No infinite series or numerical coefficient
selection is part of its definition.

\section{Exact residual bounds on the whole interval}
Using the already established $f,d_0,e$ and the differential operators
$L_D,L_E$, put
\[
 A_8=f(w^2)-\tfrac1{10}L_DF_s^{[8]},\quad
 B_8=2wd_0(w^2)-\tfrac1{10}L_DF_d^{[8]},\quad
 C_8=2e(w^2)-\tfrac1{10}L_EF_e^{[8]}.
\]
The exact scalar certificates give
\begin{equation}\label{eq:degree8bounds}
 A_8\ge3/40,\qquad |B_8|\le3/100,\qquad
 |\sin\theta\,C_8|\le1/100,\quad w=\cos\theta.
\end{equation}
For clarity, the last bound includes the factor $|\sin\theta|$;
it does not claim the stronger unweighted bound for $C_8$.

Here is a finite exact verification of all quantifiers in
\eqref{eq:degree8bounds}. Put
$\mathcal D(x)=(9-x)(9-4x)^3$, positive for $0\le x\le1$.
The rational residuals have polynomial numerators
\[
 A_8=\mathcal A(w^2)/\mathcal D(w^2),\quad
 B_8=w\mathcal B(w^2)/\mathcal D(w^2),\quad
 C_8=\mathcal C(w^2)/\mathcal D(w^2).
\]
Odd parity gives the polynomial $\mathcal B$; no division by a
vanishing coordinate enters the metric. The retained certificate
proves positivity of the three rational-coefficient polynomials
\[
 \mathcal A-\tfrac3{40}\mathcal D,\quad
 \tfrac9{10000}\mathcal D^2-x\mathcal B^2,\quad
 \tfrac1{10000}\mathcal D^2-(1-x)\mathcal C^2
\]
on $[0,1]$. Respectively two, three and two closed subintervals cover
that interval. On every subinterval all transformed Bernstein
coefficients are strictly positive over the rationals.
An independent verifier reconstructs the polynomials by direct
differentiation, checks every coefficient, verifies the endpoints
have no gaps, and recomputes all Bernstein coefficients exactly.
This proves the bounds, rather than samples them.

The type-I coefficient is $A_8\rho+B_8D+\sin\theta C_8E$.
Since $|D|,|E|\le\rho/2$, it is at least
\[
 \left(\frac3{40}-\frac12\left(\frac3{100}+\frac1{100}\right)\right)\rho
     =\frac{11}{200}\rho\ge a\rho,\qquad a=\frac1{20}.
\]
The single-potential square decomposition with $5a/8=1/32$ gives
a limiting type-I gap at least $a/3=1/60>1/80$.
On type II, direct evaluation gives
\[
 F_s^{[8]}(0)=-13841/25000,\quad F_d^{[8]}(0)=0,\quad
 F_e^{[8]}(0)=-166661/25000.
\]
Thus the same coarse bound $\mathcal B_0^{[8]}\ge12$ applies,
and the additional drift costs less than $1/12$ there.

\section{Global quantitative completion and controlled actors}
All three coefficient absolute sums are less than $8$.
On the same ellipse $E_{11/10}$,
\[
 \max\{|F_s^{[8]}|,|F_d^{[8]}|,|F_e^{[8]}|\}
     <8\cdot9(11/10)^8<2^{14}.
\]
The same holomorphic tensor, inverse, curvature and remainder bounds
therefore apply. Conditional on the preceding complete background and
full-normal curvature inputs, the written quantitative proof yields
\[
 \min\operatorname{sec}_{g_{\eps,t}^{[8]}}\ge\eps^2t^2/320,
 \qquad0<\eps\le2^{-20000},\quad0<|t|\le2^{-18000}\eps.
\]
No smallness constant is inferred from a numerical minimum.

For $A_{3/4}$, use amplitude $4a/5=1/25$ instead of $1/32$.
The same exact label SOS gives gap $3a/8=3/160$, and the controlled
independent actor pairs give $9a/25=9/500$.
Both exceed $1/80$, and type II keeps the preceding large margin.
Their quantitative proof consequently has the same constants.
No sharpness or distinct-isometry assertion is made for this version.

\paragraph{Evidence and status.}
The coefficient and interval certificates are in
\path{degree8_rational_certificate.json}. The independent checker
\path{verify_degree8_rational.py} uses direct polynomial differentiation
instead of the proposer's Chebyshev eigenvalue recurrences, and also
encloses one actual boundary-member flag with high precision.
That point value is an implementation calibration; globality uses the
written proof just stated. External mathematical review remains pending.

\maketitle
\begin{abstract}
The common analytic corrector in the companion $S^3\times S^3$ draft
has a free constant mode at the isotropic background. We turn that
global tensor into a single drift correction. Its flat restrictions
depend only on the two chiral supporting-plane labels. The moving-flat
Euler equations give an exact second-variation formula. Elementary
identities prove a uniform limiting gap $\mu/3$, with
$\mu=(3\sqrt2-1)/40$, and show that this is the best gap obtainable by
varying the amplitude of this one potential while keeping the other
data fixed. This is an internal working proof, conditional on the
background and complete normal-curvature identities in the companion
draft. It has not undergone external mathematical review.
\end{abstract}

\section{One global tensor, with no auxiliary axes}
Keep the companion tensors $g_\eps=G_\eps=C_\eps^{-1}$,
$h_\eps=G_\eps(T_*+32T_{\rm sep})G_\eps$ and the same analytic
$k_\eps=G_\eps K G_\eps$. Set
\[
 u=\im(pa),\quad v_q=\im(qb),\quad a=e_1=-\mathbf j,
 \quad b=e_2=-\mathbf k,\quad P(v)=|v|^2I-vv^T.
\]
Define the single global symmetric tensor
\begin{equation}\label{eq:theta}
 B_s=P(u)+P(v_q),\qquad
 \Theta_\eps=G_\eps\begin{pmatrix}B_s&0\\0&0\end{pmatrix}G_\eps.
\end{equation}
It is real-analytic and positive semidefinite. It is exactly the tensor
obtained by adding $1$ to the scalar $F_s$ in the common corrector.
No pointwise choice of supporting plane enters its definition.

For an actual flat with the companion parallel coordinates $(a_0,b_0)$,
the tangent vectors are $C_\eps(n,0)$ and $C_\eps(0,n)$.
Consequently its pulled-back entries are
\[
 (\Theta_\eps)_{a_0a_0}=n^TB_sn,\qquad
 (\Theta_\eps)_{a_0b_0}=(\Theta_\eps)_{b_0b_0}=0.
\]
The parameter labels $a_0,b_0$ here are flat coordinates; the fixed
quaternion parameters $a,b$ above remain unchanged.

Let $L=\operatorname{span}\{p,np\}$ and let $(n,m)$ be its chiral
labels, so the orthogonal projection to $L$ is
$\Pi_L=(I+L_nR_m)/2$. For any unit quaternion $c$,
\begin{equation}\label{eq:projection}
 |\im(pc)|^2-\langle n,\im(pc)\rangle^2
      =1-\langle\bar c,p\rangle^2-\langle\bar c,np\rangle^2
      =|\operatorname{proj}_{L^\perp}\bar c|^2.
\end{equation}
Indeed the two subtracted squares are the scalar and $n$ components
of $pc$, using cyclic invariance of the real part of quaternion products.
Thus the right side is independent of the phase of $p$ on its circle.

Write $n=(x,y,z)$ and $m=(X,Y,Z)$. The elementary identity
$\langle e_i,n e_i m\rangle=n\cdot m-2n_im_i$ gives
\begin{equation}\label{eq:sigmas}
 n^TB_sn=\begin{cases}
 \rho=1-zZ,&\text{type I},\\
 \sigma=1+xX-yY,&\text{type II}.
 \end{cases}
\end{equation}
For type I both points use $L$. For type II the second point uses
$L^\perp$, so its contribution is $|\Pi_L\bar b|^2$ rather than
$|\Pi_{L^\perp}\bar b|^2$. This explains the different sign pattern.

\section{Exact linear curvature from the moving labels}
Let $W(n)=(An)\times n$ with $A(x,y,z)=(z,0,x)$, and put
$U_\eta=W_n+\eta W_m$ for $\eta=1,-1$. The companion moving-flat
equations imply
\[
 \partial_{b_0}=-2\eps U_\eta
\]
on functions of the two labels. The flat Gram determinant is
$D_\eps$, with $D_0=5$ and $9$ on the two branches.
The flat linearized Gauss formula applied to the tensor $-\Theta_\eps$
therefore gives exactly
\begin{equation}\label{eq:FD}
 L_{g_\eps}[-\Theta_\eps]=\eps^2 F^{\Theta}_\eps,
 \qquad
 F^{\Theta}_\eps=
 \begin{cases}
 \dfrac2{D_\eps}U_+^2\rho,&\text{type I},\\[2mm]
 \dfrac2{D_\eps}U_-^2\sigma,&\text{type II}.
 \end{cases}
\end{equation}
Specifically $L[-\Theta]=\partial_{b_0}^2(n^TB_sn)/(2D_\eps)$;
there is no division by a relative circle angle and no Killing-field
assumption. At $\eps=0$ the labels are constant on every flat, so
$L_{g_0}\Theta_0=0$ on the complete zero set. That is the precise sense
in which the constant mode was free.

For type I direct differentiation gives
\begin{equation}\label{eq:Ipoly}
 U_+^2\rho=2zZ(z^2+Z^2-1-yY).
\end{equation}
This identity and the type-II version of \eqref{eq:FD} have been
reconstructed independently from the full ambient tensor curvature
formula, including both types and both signs of a nonzero $\eps$.

\section{A sharp uniform limiting gap for this potential}
Set $c=zZ$ and
\[
 A_0=x^2+X^2+y^2+Y^2+yY\ge0,
 \qquad G_0=1-c-yY\ge0.
\]
The inequalities have explicit square decompositions:
\begin{align*}
 A_0&=x^2+X^2+\tfrac12(y+Y)^2+\tfrac12(y^2+Y^2),\\
 G_0&=\tfrac12\big((z-Z)^2+(y-Y)^2+x^2+X^2\big).
\end{align*}
All identities in this section are restricted only by $|n|=|m|=1$.

The companion exact curvature identity is
$\mathcal B_0=\mu\rho$ on type I. Choose
\begin{equation}\label{eq:lambdastar}
 \lambda_* =\frac{5\mu}{8}=\frac{3\sqrt2-1}{64}.
\end{equation}
Since $F_0^\Theta=(2/5)U_+^2\rho$, the normalized type-I budget is
\[
 \mu^{-1}(\mathcal B_0+\lambda_* F_0^\Theta)
                =\rho+\tfrac14 U_+^2\rho=:q.
\]
If $c\ge0$, the exact decomposition is
\begin{equation}\label{eq:positivec}
 q=\frac13+\frac32\left(c-\frac23\right)^2
       +\frac c2\big((z-Z)^2+G_0\big)\ge\frac13.
\end{equation}
If $c\le0$, \eqref{eq:Ipoly} instead gives
\begin{equation}\label{eq:negativec}
 q=1-\frac c2-\frac c2 A_0\ge1.
\end{equation}
Thus no opposite-sign label region has been omitted.

For type II, let $J=\operatorname{diag}(1,-1,0)$ and
$V(n)=(\mathrm dW)_nW(n)$. Then $\sigma=1+n^TJm$ and
\[
 U_-^2\sigma=V(n)^TJm-2W(n)^TJW(m)+n^TJV(m).
\]
The bounds $\|W\|\le1$, $\|\mathrm dW\|\le2$ give
$|U_-^2\sigma|\le6$, and hence $F_0^\Theta\ge-4/3$.
Since $0<\lambda_*<1/16$ and the companion separator estimate gives
$\mathcal B_0\ge25/2$ on this entire branch,
\[
 \mathcal B_0+\lambda_*F_0^\Theta
       >25/2-1/12=149/12>\mu/3.
\]

\begin{proposition}\label{prop:gap}
The complete two-family zero set has limiting budget at least
$\mu/3>1/40$ for the potential correction with amplitude
\eqref{eq:lambdastar}. This is the exact best uniform limiting gap
among all real amplitudes of this one tensor with the other data fixed.
\end{proposition}
\begin{proof}
The lower bound is \eqref{eq:positivec}--\eqref{eq:negativec} and the
type-II estimate. For the upper bound, the legitimate support labels
\[
 n=m=(0,1/\sqrt3,\sqrt{2/3})
\]
have $\rho=1/3$ and $U_+^2\rho=0$. Their budget is $\mu/3$ for every
real amplitude. They are realized by the explicit regular flag
$p=e_1$, $r=np$, $q=(3p+4r)/5$: since $p$ anticommutes with $n$,
$-p^{-1}r=n=m$. Thus the upper witness is an actual point and plane.
This does not assert optimality among other tensor
corrections or other metric families.
\end{proof}

\section{A rational amplitude and quantitative transfer}
If a rational constant is preferred, $\lambda=1/16$ is also valid.
For $c\ge0$, the minimal possible value of
$z^2+Z^2-1-yY$ is $3c-2$, using
$z^2+Z^2\ge2c$ and $yY\le1-c$. Since
$\mu>81/1000$ (square $106/75<\sqrt2$),
\begin{align*}
 \mathcal B_0+\tfrac1{16}F_0^\Theta
 &\ge\frac{81}{1000}-\frac{181}{1000}c+\frac3{20}c^2\\
 &\ge\frac{15839}{600000}>\frac1{40}.
\end{align*}
For $c\le0$, $U_+^2\rho=2c(1-A_0)\ge2c$, so the budget is
$\ge\mu+c(1/20-\mu)\ge\mu$. The same type-II bound still holds.
These statements concern the $\eps=0$ limiting coefficient.

For either amplitude, use the global family
\begin{equation}\label{eq:newfamily}
 \widetilde g_{\eps,t}=g_\eps+\eps t h_\eps+
                  t^2(\eps^2 k_\eps-\lambda\Theta_\eps).
\end{equation}
The complete normal-minimum and compact-complement argument of the
companion draft applies with the stronger limiting gap. Moreover the
explicit quantitative constants in the quantitative appendix transfer:
the complex tensor bound is $\|\Theta_\eps\|<4\cdot16=2^6$,
$|\lambda|<1$, and \eqref{eq:FD} has
$|\partial_\eps F^\Theta_\eps|<2^{10}$ because
$|U_\eta^2\sigma_\eta|\le6$, $D_\eps>4$, $|D_\eps'|<13$.
The type-I bound follows from the same Jacobian estimate with
$\sigma_{\rm I}=1-n_3m_3$. These are precisely the bounds needed in
that appendix; no derivatives of a singular $1/\eps^2$ tensor are used.
Thus its proposed interval $\eps\le2^{-20000}$,
$|t|\le2^{-18000}\eps^2$ and lower bound $\eps^2t^2/320$ hold for
\eqref{eq:newfamily}, conditional on the same prior inputs and the
written quantitative proof.

\paragraph{Scope.}
The exact polynomial checker verifies the identities modulo the two
unit-sphere equations. Separate ambient curvature tests calibrate the
Gauss/Euler formula. Neither finite positive samples nor a local
optimizer certify an all-flag finite-$\eps$ interval. Negative budgets
at larger fixed parameters do not refute the sufficiently-small
construction or exclude further common corrections. External
mathematical review remains pending.

\maketitle
\begin{abstract}
We give a proposed quantitative completion of the companion construction
on $S^3\times S^3$. A closest-point argument uses complete normal disks
without requiring an independently quantified tubular retraction.
Uniform complex flag charts control curvature and the full normal
Schur coefficient. Very coarse dyadic constants then give an explicit
parameter member. This appendix is conditional on the geometric and
exact curvature inputs of the companion working draft, which remain
subject to external mathematical review. The arithmetic checker verifies
the displayed scalar inequalities, not these geometric inputs.
\end{abstract}

\section{Inputs and statement}
Use exactly the globally defined tensors of the companion draft:
\[
\begin{gathered}
 g_\eps=G_\eps=C_\eps^{-1},\quad
 h_\eps=G_\eps(T_*+32T_{\rm sep})G_\eps,\quad
 k_\eps=G_\eps K G_\eps,\\
 s_\eps=-\Theta_\eps,\qquad\lambda_*=(3\sqrt2-1)/64.
\end{gathered}
\]
Here $K$ uses the infinite analytic Chebyshev series, not the alternative
degree-$30$ polynomial tensor. The actor basis is
$(-\mathbf j,-\mathbf k,-\mathbf i)$; the actual round Hopf fields
$E_i(p)=e_i p$ have structure constants $2\epsilon_{ijk}$.
The proposed metric is
\begin{equation}\label{eq:metric}
 g_{\eps,t}=g_\eps+\eps t h_\eps+
                 t^2(\eps^2 k_\eps+\lambda_*s_\eps).
\end{equation}

We explicitly retain the following inputs from that draft. They are
mathematical statements with proofs and exact certificates there;
they are not inferred from finite samples.
\begin{enumerate}
\item For $|\eps|\le1/100$, the background is nonnegatively curved.
In the source flag bundle $\mathcal E=\Gr_2(TM)$, the complete zero set
$Z=Z_{\rm I}\sqcup Z_{\rm II}$ is independent of $\eps$ under
$\Psi_\eps(x,P)=(x,C_\eps P)$, and both branches are compact smooth
six-dimensional submanifolds. The full ambient flag dimension is $14$.
\item For the source round Sasaki/base metric with vertical
$\operatorname{Hom}(P,P^\perp)$ Hilbert--Schmidt norm, the normal Hessian
of $\Sec_{g_\eps}\circ\Psi_\eps$ is at least $1/108$.
\item If $\tau$ is the norm of the four wedge residuals of the companion
draft, then globally
\[
 \Sec_{g_\eps}(C_\eps P)\ge\tau^2/72,\qquad
 d_{\rm S}(P,Z)\le22\tau\quad\hbox{if }\tau\le1/1000.
\]
\item $h_\eps$ is first-null on the entire $Z$. Write
$\mathcal B_\eps=Q_\eps(h_\eps)+L_\eps k_\eps$, using the complete
point-and-plane normal quotient. On $Z$,
\[
 L_\eps s_\eps=\eps^2 F_\eps,\qquad
 F_\eps=\frac2{D_\eps}U_\eta^2\sigma_\eta,
\]
where $\sigma_+=1-n_3m_3$, $\sigma_-=1+n_1m_1-n_2m_2$,
$|U_\eta^2\sigma_\eta|\le6$, and $D_\eps$ is the flat Gram determinant.
The exact identities and square certificates give
\begin{equation}\label{eq:gap0}
 \mathcal B_0+\lambda_*F_0\ge1/80 \quad\hbox{on all of }Z.
\end{equation}
\item The three scalar functions defining $K$ extend holomorphically
to the certified complex neighborhood of $[-1,1]$. On that neighborhood
their common absolute bound $2^{14}$ is valid. In particular, disks of
radius $1/440$ around the real interval lie in that neighborhood.
\end{enumerate}
The appendix proves all additional quantitative estimates used below;
it does not silently replace any one of these inputs by a program exit.

\begin{theorem}[Proposed quantitative completion]\label{thm:quant}
Subject to the preceding inputs for the companion tensors, the metric
\eqref{eq:metric} is smooth positive definite and satisfies
\[
 \min\Sec_{g_{\eps,t}}\ge\frac{\eps^2t^2}{320}
\]
whenever
\[
 0<\eps\le2^{-20000},\qquad
 0<|t|\le2^{-18000}\eps^2.
\]
In particular $\eps=2^{-20000}$ and $t=\eps^3=2^{-60000}$ give
\[
 \min\Sec_{g_{\eps,\eps^3}}
       \ge 2^{-160000}/320>2^{-160009}.
\]
No claim of useful numerical conditioning or sharpness is made.
\end{theorem}

\section{A fixed product flag metric}
The six global round Hopf fields trivialize the source bundle as
\[
 \mathcal E=(S^3\times S^3)\times\Gr_2(\R^6).
\]
Give it the product metric $g_*$, using the round base metric and the
canonical Grassmann metric whose tangent norm is
$\|A\|_{\rm HS}$ for $A:P\to P^\perp$. This is an auxiliary flag
metric, not the perturbed metric on $M$.

If a tangent vector has base part $X=(X_p,X_q)$ and product vertical
part $A$, its Sasaki vertical part is
\[
 A+\pi_{P^\perp}\Omega_X|_P,
 \qquad \Omega_X=\operatorname{diag}(\sk(X_p),\sk(X_q)),
\]
up to an irrelevant sign convention. Its added Hilbert--Schmidt norm
is at most $\sqrt2|X|$. Consequently both comparisons below hold:
\begin{equation}\label{eq:metriccomp}
 \frac18g_*\le g_{\rm S}\le8g_*.
\end{equation}
Indeed $a\le b+\sqrt2|X|$ implies
$|X|^2+a^2\le5|X|^2+2b^2\le5(|X|^2+b^2)$;
interchanging the two vertical parts proves the reverse comparison.
The constant $8$ is a convenient weakening.

The Hessian at a minimum has kernel $TZ$. On the $g_*$-orthogonal
normal $N^*_zZ$, distance to $TZ$ in the two tangent norms, rather
than an equality of their orthogonal complements, gives
\begin{equation}\label{eq:Hlower}
 H_\eps\ge\frac1{108\cdot8}I>mI,
 \qquad m=2^{-16}.
\end{equation}
This proves the conversion on the full normal quotient, including all
exceptional fixed-base strata.

\section{Uniform complex charts and tensor bounds}
Set
\[
 R=2^{-100}.
\]
At any real source flag $z=(p_0,q_0,P_0)$, the $g_*$ exponential
has an explicit formula. For base coefficient vectors $X_p,X_q$,
use $p=\exp(X_p)p_0$, $q=\exp(X_q)q_0$. For
$A:P_0\to P_0^\perp$, rotate the source plane by
\[
 \exp\begin{pmatrix}0&-A^T\\A&0\end{pmatrix}.
\]
These formulas extend holomorphically to complex coordinates.
Any real orthonormal linear subspace of the $14$ tangent coordinates,
in particular $N^*_zZ$, has the same estimates.

Give each flag coordinate, $\eps-\eps_0$, and each independent metric
coefficient below a complex disk of radius $R$, where
$|\eps_0|\le1/100$. Two additional ordered Hopf-flow slots of radius
$R$ will be used to compute curvature. Complex quaternion conjugation
means the complex-linear algebraic conjugation, not Hermitian
conjugation. All metric transposes and contractions remain bilinear;
only estimates use Hermitian norms.

There are at most $14$ flag coordinates. The complex exponential
generators have norm at most $\sqrt{42}R$ on the base and
$\sqrt{28}R$ for the plane rotation. Including the two flow slots,
the inequalities $e^x-1<2x$ for $x<1/2$ give the deliberately coarse
bounds
\[
 \max(\|p-p_0\|,\|q-q_0\|)<\delta=2^{10}R,
 \qquad\|U-U_0\|,\|V-V_0\|<2^{10}R,
\]
for an initially real orthonormal source pair $U_0,V_0$.
The complex points remain algebraic unit quaternions, and the rotated
pair remains bilinearly orthonormal. Their Hermitian norms are $<2$.

For the complex chiral map $V_-$, the columnwise quaternion product
estimate gives
\[
 \|\Delta V_-\|<24\delta<2^{15}R.
\]
At the real center $I\le C_{\eps_0}<6I$. Expanding
$VPV^T-V_0P_0V_0^T$ in three differences, and including $V_+$, gives
\[
 \|\Delta C\|<10\cdot2^{15}R+10R<2^{20}R<1/2.
\]
Thus $G=C^{-1}$ is holomorphic, $\|G\|<2$,
$\|G-G_{\eps_0}\|<2^{21}R$, and $\|C\|<8$.
The relative quaternion $qp^{-1}=(w,v)$ changes by less than
$6\delta<1/440$. The scalar corrector functions therefore remain
within their certified holomorphic domain.

The same elementary source bounds as in the companion tensor estimate
now give, throughout this larger set of chart and flow slots,
\begin{align*}
 \|T_*\|&<8,&\|T_{\rm sep}\|&<16,&\|h_\eps\|&<2^{12},\\
 \|K\|&<40\cdot2^{14}<2^{20},&\|k_\eps\|&<2^{22},&
 \|s_\eps\|&<2^6.
\end{align*}
For clarity, the three source factors multiplying the scalar functions
in $K_{pp}$ have norms $<16$, $<8$, and $<16$, respectively;
the latter uses $\|v^T(u\times v_p)\|<16$.
For the potential, its source $B_s$ has norm $<16$, so
$\|s_\eps\|<4\cdot16=2^6$.
These statements use $\|ab\|\le2\|a\|\|b\|$ for complex quaternions
and $\|\sk(v)\|\le2\|v\|$; no real-only positivity identity is
extended to a complex metric.

Consider the independent affine family
\begin{equation}\label{eq:affine}
 \widehat g=G_\eps+\alpha h_\eps+\beta k_\eps+\gamma s_\eps,
 \qquad |\alpha|,|\beta|,|\gamma|\le R.
\end{equation}
Its total variation from the real-center $G_{\eps_0}$ is $<2^{24}R$,
and $\|\widehat g\|<4$, $\|\widehat g^{-1}\|<16$ by Neumann
inversion, since $G_{\eps_0}^{-1}<6I$.
The actual family \eqref{eq:metric} is included by
$(\alpha,\beta,\gamma)=(\eps t,\eps^2t^2,\lambda_*t^2)$ for $|t|\le R$.

\section{A holomorphic bound for the sectional function}
The actual plane vectors are $u=C_\eps U$, $v=C_\eps V$.
They have norms $<16$, with variations from their real-center values
$<2^{22}R$. Every entry of their $\widehat g$ Gram matrix changes by
less than $2^{31}R$. For example the three terms in the difference of
$u^T\widehat g u$ are bounded by
\[
 2^{22}R\cdot4\cdot16
 +6\cdot2^{24}R\cdot16+6\cdot2^{22}R<2^{31}R.
\]
At the real center the Gram matrix is the restriction of $C_{\eps_0}$
to $P_0$, so its determinant is $\ge1$ and its entries have absolute
value $\le6$. With $d=2^{31}R$, the determinant variation is
$\le24d+2d^2<1/2$. The complex area denominator consequently has
absolute value $>1/2$ throughout the polydisk.

Two ordered complex flow slots and Banach-valued Cauchy estimates give
for the metric's global Hopf-frame components
\[
 |E_i\widehat g_{jk}|\le4/R=2^{102},\qquad
 |E_aE_i\widehat g_{jk}|\le4/R^2=2^{202}.
\]
The two slots are separate even if the fields coincide, so these are
ordered derivatives with the actual noncommuting fields. The Koszul
formula, including all structure constants $0,\pm2$, gives the
following conservative component/vector bounds:
\begin{center}
\begin{tabular}{lc}
\toprule
quantity & bound\\\midrule
lowered connection entry $B_{ij,k}$ & $2^{104}$\\
ordered derivative $E_aB_{ij,k}$ & $2^{204}$\\
raised connection vector $\Gamma_{ij}$ & $2^{112}$\\
ordered derivative $E_a\Gamma_{ij}$ & $2^{224}$\\
raised curvature component & $2^{232}$\\
lowered curvature component & $2^{237}$\\
full covariant curvature Hilbert norm & $2^{243}$\\
\bottomrule
\end{tabular}
\end{center}
For example, differentiation of the inverse gives
$E_a\Gamma=-\widehat g^{-1}(E_a\widehat g)\Gamma+
\widehat g^{-1}E_aB$. The curvature formula then has two derivative
terms, at most twelve quadratic connection terms and at most twelve
bracket terms, with the displayed bounds. The arithmetic companion
checks each coarse inequality.

Contracting four vectors of norm $<16$ and dividing by the area gives
the holomorphic source sectional function the uniform bound
\begin{equation}\label{eq:complexsup}
 |\Sec_{\widehat g}(C_\eps P)|<2^{260}<2^{512}.
\end{equation}
This uses the full curvature formula, with spatially varying tensor
coefficients, and does not assume that any drift field is Killing.

There are at most $20$ variables including the auxiliary slots.
On the inner polydisk of radius $R/2$, a derivative of total order
$k\le8$ has multilinear Euclidean operator norm at most
\[
 2^{512} k!(2/R)^k20^k< M,\qquad M=2^{4096}.
\]
The same bound holds both for the affine family and, directly by its
holomorphic substitution and the same supremum, for the actual family
in variables $(y,\eps,t)$. We do not differentiate a previously coarse
real bound or omit derivatives of the chart.

\section{Quantitative continuity of the full normal coefficient}
At $z\in Z$, restrict a product exponential chart to $N^*_zZ$.
For the affine family's sectional function at $(y,\alpha,\beta,\gamma)=0$,
put
\[
 H_\eps=D_y^2f,\quad \ell_\eps=D_y\partial_\alpha f,
 \quad A_\eps=\tfrac12\partial_\alpha^2f,
 \quad K_\eps=\partial_\beta f.
\]
The normal spaces are fixed source normal spaces, independent of
$\eps$. All these quantities and their $\eps$ derivatives are bounded
by $M$ in their Euclidean operator norms. They are real here.
From \eqref{eq:Hlower}, $\|H_\eps^{-1}\|\le m^{-1}$.
The intrinsic full normal expression is
\[
 \mathcal B_\eps=A_\eps+K_\eps-
              \tfrac12\ell_\eps^TH_\eps^{-1}\ell_\eps.
\]
For fixed source moments $n,m$, write
$\alpha_0=1+\eps a$, $\beta_0=1+\eps b$, $|a|,|b|\le1$.
Then $D_{\rm I}=1+2(\alpha_0+\beta_0)>4$ and
$D_{\rm II}=(1+2\alpha_0)(1+2\beta_0)>8$.
Their $\eps$ derivatives have absolute values at most $4$ and $13$.
Since $|U_\eta^2\sigma_\eta|\le6$, $|\partial_\eps F_\eps|<2^{10}$.
Differentiating the inverse matrix exactly therefore yields
\begin{equation}\label{eq:Qprime}
 \left|\partial_\eps(\mathcal B_\eps+\lambda_*F_\eps)\right|
 \le2M+M^2m^{-1}+\tfrac12M^3m^{-2}+2^{10}
 <2^{12400}.
\end{equation}
No fixed-base inverse is used at a diagonal flag. By
\eqref{eq:gap0}--\eqref{eq:Qprime}, for $0\le\eps\le2^{-20000}$,
\begin{equation}\label{eq:gapeps}
 \mathcal B_\eps+\lambda_*F_\eps\ge1/160.
\end{equation}

\section{Complete normal disks without a reach estimate}
Set $r=2^{-5000}$ and fix $z\in Z$. Write $f_\eps(y,t)$ for the
actual sectional function on its complete product-normal disk $|y|\le r$.
The derivative estimate and $2Mr<m/2$ imply
\[
 D_y^2f_\eps(y,t)\ge(m/2)I \quad (|y|,|t|\le r).
\]
First-nullness on the whole $Z$ gives $f_\eps(0,0)=0$,
$D_yf_\eps(0,0)=0$, $\partial_tf_\eps(0,0)=0$ and
$\|D_yf_\eps(0,t)\|\le2M|t|$. If
$|t|\le rm/(8M)$, the outward radial derivative on $|y|=r$ is positive.
The minimum on the closed normal disk is therefore attained at an
interior point $y_*$, and strong convexity gives
\[
 |y_*|\le4Mm^{-1}|t|.
\]
The total quadratic Taylor polynomial at $(0,0)$ is
\[
 \tfrac12 y^TH_\eps y+
 \eps t\ell_\eps^Ty+
 \eps^2t^2(A_\eps+K_\eps+\lambda_*F_\eps).
\]
Its minimum over $y\in\R^8$ is
$\eps^2t^2(\mathcal B_\eps+\lambda_*F_\eps)$.
The total third derivative bound implies at $(y_*,t)$ an error of
absolute value at most
\[
 M(4M/m+1)^3|t|^3< C|t|^3,\qquad C=2^{17000}.
\]
For $0<|t|\le2^{-18000}\eps^2$, all the preceding disk conditions
hold and $C|t|\le2^{-1000}\eps^2<\eps^2/320$.
Together with \eqref{eq:gapeps}, this gives the required lower bound
on every such normal disk, uniformly in $z$.

It remains to justify that these disks cover a genuine neighborhood
without assuming a numerical reach for $Z$. Every source flag $x$ with
$d_*(x,Z)\le r$ has a closest point $z\in Z$ by compactness. A
minimizing product geodesic from $z$ to $x$ starts orthogonally to
$TZ$, by the first variation of length, and has initial vector
$y\in N^*_zZ$ with $|y|\le r$. Thus $x=\exp^*_z y$ is in one of
the disks just estimated. No uniqueness of the closest point or
smooth retraction is needed. This argument includes both zero
branches and their exceptional fixed-base strata.

\section{Complement, positive definiteness and the explicit member}
If $d_*(x,Z)\ge r$, \eqref{eq:metriccomp} gives
$d_{\rm S}(x,Z)\ge r/\sqrt8$. The wedge-distance input therefore gives
\[
 \Sec_{g_\eps}(\Psi_\eps x)
 \ge\frac{r^2}{8\cdot34848}>2^{-10020}.
\]
The global chart estimate at an arbitrary real flag, not just a zero,
gives $|f_\eps(x,t)-f_\eps(x,0)|\le M|t|$.
For the proposed interval this is $<2^{-10021}$, while the desired
$\eps^2t^2/320$ is also $<2^{-10021}$.
This proves the same bound on the complement.

Finally, $G_\eps>I/6$ and the perturbation's real matrix norm is at most
\[
 2^{12}|t|+2^{23}t^2<1/12.
\]
Thus \eqref{eq:metric} is everywhere positive definite. Global
smoothness is inherited from the companion analytic tensors.
Since $2^{-20000}<2^{-18000}$, the path $t=\eps^3$ is in the interval.
This proves Theorem~\ref{thm:quant}, conditional on its stated inputs.

\begin{theorem}[Transfer to a different drift tensor]
Replace $\lambda_*s_\eps$ in \eqref{eq:metric} by
$\lambda\widetilde s_\eps$, where $|\lambda|\le1$ is fixed.
Suppose $\widetilde s_\eps$ has a holomorphic extension on the same
chart polydisks with norm $<2^6$, and on the complete source zero set
\[
 L_\eps\widetilde s_\eps=\eps^2\widetilde F_\eps,
 \quad |\partial_\eps\widetilde F_\eps|<2^{10},\quad
 \mathcal B_0+\lambda\widetilde F_0\ge1/80.
\]
Then Theorem~\ref{thm:quant} holds with exactly the same explicit
interval and lower bound for the replaced metric.
\end{theorem}
\begin{proof}
The affine-family metric bound and its holomorphic sectional bound
use only the stated tensor norm. The actual coefficient substitution
now has $\gamma=\lambda t^2$, still of modulus $\le R$.
In \eqref{eq:Qprime} the drift derivative is at most $2^{10}$,
already the conservative term used there. Replace $\lambda_*F$ by
$\lambda\widetilde F$ in the gap and normal quadratic polynomial.
Every remaining disk, complement and definiteness estimate is unchanged.
\end{proof}

\section{A larger interval from the parameter structure}
\begin{theorem}[A larger interval using the exact parameter structure]\label{thm:larger}
For the family \eqref{eq:metric}, and for the transferred family of the preceding
theorem, the same bound $\min\Sec\ge\eps^2t^2/320$ also holds on
\[
 0<\eps\le2^{-20000},\qquad0<|t|\le2^{-18000}\eps.
\]
In particular $t=\eps^2$ is allowed and gives
$\min\Sec\ge\eps^6/320$. At the boundary member
$\eps=2^{-20000},t=2^{-38000}$ the lower bound is
$2^{-116000}/320>2^{-116009}$.
\end{theorem}
\begin{proof}
The only change is a more precise normal-disk remainder. At $\eps=0$
the entire metric family is even in $t$, at every source flag. Therefore
$\partial_t^3 f_0(0,0)=0$. The joint fourth derivative bound gives
$|\partial_t^3f_\eps(0,0)|\le M\eps$. Also
\[
 \|D_yf_\eps(0,t)-\eps t\ell_\eps\|\le Mt^2.
\]
For $|t|\le\eps$, the normal gradient is at most $2M\eps|t|$.
The same radial argument and strong convexity give an interior minimum
and $|y_*|\le B\eps|t|$, with $B=8M/m$, since
$\eps|t|\le rm/(8M)$ on the stated interval.

Expand first in $y$ at fixed $t$. Relative to the quadratic polynomial
used above, the fixed-$y=0$ Taylor error is at most
$M\eps|t|^3+Mt^4$, the gradient error contributes at most
$Mt^2|y_*|$, and the normal Hessian variation contributes at most
$M(|t|+|y_*|)|y_*|^2$. Thus the entire error is bounded by
\[
 M(2+B+B^2+B^3)\eps|t|^3
             <2^{17000}\eps|t|^3.
\]
Here $|t|\le\eps\le1$ was used, and all derivatives are derivatives
of the full source sectional function in the complete normal chart.
The error is less than $\eps^2t^2/320$ when
$|t|\le2^{-18000}\eps$, so the coefficient bound $1/160$ proves
the same normal-disk conclusion. The normal radius condition, complement
bound $M|t|<2^{-10021}$, positive definiteness, and the claimed target
below the complement margin all hold on this larger interval; their
exact arithmetic is included in the companion checker. The closest-point
covering argument is unchanged. This proves the assertion globally.
\end{proof}

\section{Evidence and interpretation}
\path{quantitative_constants.py} checks the listed exact scalar inequalities
with rational arithmetic; the output identifies the constants and scope.
The proof of the complex domain, the ordered curvature bounds, the
normal-disk argument and all prior inputs remain written proofs.
Neither that checker nor a positive evaluation at one flag proves a
global theorem on its own. Independent external mathematical review
is still required for this internal research draft.

The proposed explicit member should not be evaluated with ordinary
floating-point numbers: its parameter underflows in binary64 and its
curvature is of order $2^{-160000}$. The dyadic formulas are exact;
the infinite scalar series are part of the metric definition.
A separate high-precision interval calculation, if supplied, is a
pointwise implementation check, not the proof of the global bound.
Intermediate negative terms, non-Killing drift fields and failures of
larger-parameter trial members are permitted throughout this argument.